\documentclass{siamltex}
\ifdefined\pdfminorversion
\fi

\usepackage[english]{babel}
\usepackage[a4paper,top=2.5cm,bottom=2.5cm,left=3cm,right=3cm]{geometry}
\usepackage{amsmath,amssymb,mathtools}
\usepackage{graphicx}
\graphicspath{{figures/}}
\usepackage{booktabs}
\usepackage{placeins}
\usepackage{algorithm}
\usepackage{algpseudocode}
\usepackage{microtype}
\usepackage{xcolor}
\usepackage{lineno,multirow,bm,ulem,mathrsfs,tikz,here,enumitem}
\usetikzlibrary{matrix,calc}
\usepackage[colorlinks=true,allcolors=blue]{hyperref}

\newtheorem{remark}[theorem]{Remark}

\newcommand{\R}{\mathbb{R}}
\newcommand{\one}{\mathbf{1}}
\newcommand{\bigO}{\mathcal{O}}

\newcommand{\nnz}{\operatorname{nnz}}
\newcommand{\eps}{\varepsilon}

\newcommand{\core}[1]{\mathbf{C}^{(#1)}}
\newcommand{\norm}[1]{\left\lVert #1\right\rVert}

\makeatletter
\newcommand*{\rom}[1]{\expandafter\@slowromancap\romannumeral #1@}
\makeatother

\DeclareMathAlphabet{\mathpzc}{OT1}{pzc}{m}{it}
\title{Quantized Tensor-Train PageRank:\\
	Exact Ranks, Positive Approximations, and Structured Solvers}
\author{A. El Hachimi\footnotemark[1]\thanks{CEA.DES.IRESNE.DEC.SESC.LMCP, Cadarache, F-13108 Saint-Paul-lez-Durance, France. Email: anas.elhachimi@cea.fr}, 
	\and M. Boubekraoui\footnotemark[2]\thanks{Laboratory LAMAI, Faculty of Sciences and Technologies, Cadi Ayyad University, Marrakech, Morocco. Email: maryam.boubekraoui@ced.uca.ma}, 
	 \and S. S. Capizzano\footnotemark[3]\thanks{Department of Science and High Technology, University of Insubria, Via Valleggio 11, 22100 Como, Italy. Email: stefano.serracapizzano@uninsubria.it}}

\usepackage{hyperref}

\begin{document}
\maketitle 

\begin{abstract}
In this work, we study classical linear PageRank on product state spaces using TT and QTT representations. For binary product transitions and separable personalization, we characterize every exact TT rank of the PageRank solution by the numbers of distinct products of local eigenvalues on the two sides of each cut. This gives sharp homogeneous rank formulas and examples with maximal exact solution ranks even when the transition matrix has TT-matrix rank one. In contrast, truncating the Neumann series gives approximation ranks that, for fixed damping factor and accuracy, are independent of the number of modes. Replacing its tail by the product stationary distribution yields positive, normalized approximations with bounds uniform in the damping factor under a local mixing assumption, at the cost of a logarithmic dependence on the number of modes. We also derive a minimal positive product decomposition in the homogeneous binary case, and exact and approximate ranks for a two-block multilayer model. Rounded QTT power iteration and two-site MALS are evaluated on two families of structured models. A heterogeneous product example with $2^{32}$ states has exact middle rank $65536$, but MALS approximates it with maximum TT rank eight and a residual-based $\ell_1$ error bound below $10^{-10}$. Symmetry-reduced solvers are faster on the homogeneous examples, while QTT still gives compact solutions in the heterogeneous cases, where this reduction is not available.
\end{abstract}


\section{Introduction}
Markov chains on product state spaces arise whenever a
stochastic system is made of many interacting components. Examples include
parallel processes and distributed algorithms modeled by coupled stochastic
automata \cite{Plateau1985,Stewart1994}, components of a system in
reliability engineering \cite{Nakagawa2011}, molecular species in chemical
reaction networks \cite{KazeevSchwab2015}, and nodes and layers in multilayer
networks \cite{DeDomenicoEtAl2013}. In such chains, the state is a tuple of
local states, and the state space is the Cartesian product of the local state
spaces. The number of states therefore grows exponentially with the number
of components \cite{Plateau1985,BoltenEtAl2018}. In most applications, the
quantity of interest is the stationary distribution, which describes the
long-term behavior of the chain \cite{Stewart1994,Seneta2006}. On a product
state space, computing it becomes a high-dimensional problem: with only
thirty-two binary components, an explicit vector already has more than four
billion entries.

PageRank \cite{PageEtAl1999,LangvilleMeyer2006} is one of the
best-known applications of stationary distributions. It measures the
importance of the nodes of a directed network through a random walk with
teleportation, and beyond web search it is used in bibliometrics, biology and
network analysis \cite{Gleich2015}. Let $A\in\R^{N\times N}$ be the adjacency
matrix of a directed graph with $N$ nodes, with $A_{ij}=1$ if there is a link
from node $j$ to node $i$ and $A_{ij}=0$ otherwise;
nonnegative weights are also allowed. Let $\delta_j=\sum_{i=1}^{N}A_{ij}$ be
the out-degree (or weighted out-degree) of node $j$, and define the
column-substochastic matrix
\begin{equation}
	P_{ij}=
	\begin{cases}
		A_{ij}/\delta_j, & \delta_j>0,\\
		0, & \delta_j=0.
	\end{cases}
	\label{eq:P-substochastic}
\end{equation}
Let $\one$ denote the vector of all ones, let
$\mathcal D=\{j:\delta_j=0\}$ be the set of dangling nodes, with indicator
vector $\one_{\mathcal D}\in\{0,1\}^{N}$, and let $v\ge0$ be a probability
vector, $\one^Tv=1$; $v$ is called the
personalization (or teleportation) vector. A dangling node
has a zero column in $P$, so a random walk reaching it cannot continue
\cite{LangvilleMeyer2006,IpsenSelee2008}. A common dangling correction, which
we use throughout, redistributes the mass at such nodes according to $v$,
\begin{equation}
	\widetilde P=P+v\one_{\mathcal D}^T,
	\label{eq:dangling}
\end{equation}
which makes the matrix column-stochastic. The
matrix $\widetilde P$ may still be reducible, in which case its stationary
distribution need not be unique, or periodic, in which case the power method
need not converge. Teleportation removes both difficulties
\cite{LangvilleMeyer2006,Gleich2015}: for a damping parameter
$\alpha\in(0,1)$ the Google matrix is
\begin{equation}
	G=\alpha\widetilde P+(1-\alpha)v\one^T.
	\label{eq:google}
\end{equation}
At each step, the associated Markov chain follows
$\widetilde P$ with probability $\alpha$ and jumps to a node chosen according
to $v$ with probability $1-\alpha$. The PageRank vector is the unique
normalized nonnegative solution of $Gx=x$, $\one^Tx=1$, or, equivalently, of
\begin{equation}
	(I-\alpha\widetilde P)x=(1-\alpha)v.
	\label{eq:linsys}
\end{equation}
Since $\|\alpha\widetilde P\|_1=\alpha<1$, this system is
nonsingular, and the Neumann series
$(I-\alpha\widetilde P)^{-1}=\sum_{t\ge0}\alpha^t\widetilde P^t$ shows that
$x\ge0$ \cite{LangvilleMeyer2006,Gleich2015,H-SSC,C-SSC}. In particular, the solution is
unique even for merely nonnegative $v$, and $x>0$ when $v>0$.

The classical power iteration
\begin{equation}
	x_{\ell+1}=\alpha\widetilde P x_\ell+(1-\alpha)v
	\label{eq:power}
\end{equation}
converges linearly with factor $\alpha$ in the $1$-norm.
Many other efficient methods are available, including extrapolation
techniques \cite{KamvarEtAl2003} and Krylov subspace methods
\cite{GolubGreif2006}; see \cite{Berkhin2005,LangvilleMeyer2006} for surveys.
When dangling-node corrections are applied through matrix-vector products
rather than by forming $v\one_{\mathcal D}^T$, a standard sparse implementation requires
\begin{equation}
	\text{memory }\bigO(N+\nnz(A)),
	\qquad
	\text{work per power step }\bigO(N+\nnz(A)).
	\label{eq:sparse-cost}
\end{equation}
This is acceptable for large sparse graphs, but not when $N$
grows exponentially with the number of components, as for PageRank on
Kronecker graphs and multilayer networks, including accepted solves with
$2^{55}$ states in our experiments. Any tensor approach should therefore be compared against
\eqref{eq:sparse-cost}, rather than against dense $\bigO(N^2)$ storage.

Markov chains with Kronecker structure have long been handled
without forming the full transition matrix. Descriptor methods, developed for
stochastic automata networks and structured Markov models, multiply vectors
directly by sums of Kronecker products
\cite{Plateau1985,FernandesPlateauStewart1998,Buchholz1999}. These methods
avoid storing the matrix, but they still store vectors of length $N$. For such
product state spaces, low-rank tensor formats offer an alternative that also
avoids storing these vectors. Suppose that the
node index admits a factorization
\begin{equation}
	N=n_1n_2\cdots n_d,
	\qquad
	i\longleftrightarrow(i_1,\ldots,i_d),
\end{equation}
so that vectors and matrices can be interpreted as high-order tensors.
Such factorizations arise naturally in Kronecker graph models,
which provide a source of multiplicative graph structure
\cite{LeskovecEtAl2010}, and in multilayer networks, where product state
spaces come from the modeling itself \cite{DeDomenicoEtAl2013,KivelaEtAl2014}.
The tensor-train (TT) representation expresses a high-order
tensor through a sequence of low-dimensional cores \cite{Oseledets2011}, while
quantized tensor trains (QTT) exploit additional structure obtained by folding
large dimensions into smaller modes \cite{Oseledets2010,Khoromskij2011}.
Binary QTT uses $n_k=2$ and $d=\log_2N$. Small TT ranks permit computation
without storing a length-$N$ vector, and storage becomes
logarithmic in $N$ when the ranks remain bounded. These formats have been used
to approximate stationary distributions of chemical reaction networks
\cite{KazeevSchwab2015} and of communicating Markov processes
\cite{KressnerMacedo2014}, and to build multigrid solvers for
tensor-structured Markov chains \cite{BoltenKahlSokolovic2016,BoltenEtAl2018}.

Tensor structure has also been exploited for PageRank itself,
in several ways. Multilinear PageRank \cite{GleichLimYu2015} models
higher-order dependencies through a transition probability tensor and leads
to a nonlinear eigenvector equation, for which several dedicated solvers have
been proposed \cite{BentbibBoubekraouiJbilou2025,BoubekraouiBentbibJbilou2023,BoubekraouiTahiri2026,MeiniPoloni2018}. In network
alignment, IsoRank \cite{SinghXuBerger2008} computes a PageRank vector on the
Kronecker product of the input graphs. When the personalization has low rank,
the power iterates are sums of a few rank-one terms, which leads to fast
low-rank algorithms \cite{KolliasMohammadiGrama2012,NassarEtAl2018}. For
multilayer networks, eigenvector centralities have been computed with
nonnegative TT power iterations \cite{ShcherbakovaTudiscoTyrtyshnikov2025} and
through coupled node and layer centralities \cite{TudiscoArrigoGautier2018};
both lead to multi-homogeneous, nonlinear maps. These works either solve
nonlinear problems or use low-rank iterates as a computational tool. They do
not characterize the exact TT ranks of the linear PageRank vector, nor do they
give positive low-rank approximations of it.

In this paper, we study the linear PageRank system on
structured product state spaces from this point of view. The simplest
structured model is a Kronecker-product Markov chain
\begin{equation}
	P=P_1\otimes P_2\otimes\cdots\otimes P_d,
	\label{eq:kronecker-markov-intro}
\end{equation}
where each $P_k\in\R^{n_k\times n_k}$ is a column-stochastic transition matrix.
Such a representation describes independent local transitions with
synchronous updates and provides a compact description of a Markov chain on a
product state space. The product of the local stationary
distributions is a stationary distribution of $P$, so it is separable and has
TT rank one. Teleportation destroys this structure. The PageRank system
\eqref{eq:linsys} itself is unchanged; only its data inherit the product
structure. If, in addition, $v=v_1\otimes\cdots\otimes v_d$, the Neumann
series gives
\[
x=(1-\alpha)\sum_{t\ge0}\alpha^t\,
(P_1^tv_1)\otimes\cdots\otimes(P_d^tv_d).
\]
Each term is separable, but their sum is in general not,
so the TT ranks of $x$ can be large even when $P$ is a single Kronecker
product. More
precisely, we ask two questions. What are the exact TT ranks of the PageRank
vector? And how well can it be approximated with small TT ranks, while
preserving positivity and normalization? We note that a
product state space does not, by itself, imply that the transition matrix is
a single Kronecker product, and that arbitrary vertex orderings need not yield
small ranks.

We work with the classical linear PageRank system in TT/QTT
format, without modifying the Markov model, and focus on the exact and
approximate ranks of its solution and on positive decompositions, not on new
tensor solvers. Our proofs combine the PageRank resolvent,
through the expansion of the PageRank vector in terms of the eigenvalues of
the transition matrix \cite{SerraCapizzano2005}, with Cauchy determinant
identities, symmetric tensor spaces, and positive quadrature.
The latter connects the homogeneous binary case to completely positive tensor
decompositions \cite{FanNieZhou2018}. We also use classical
tools, namely resolvent estimates and elementary TT arithmetic. Classical
dangling-node elimination \cite{IpsenSelee2008} and count-chain aggregation
\cite{ZhouLange2009} provide complementary reductions.

Our main contributions are the following.
\begin{enumerate}
	\item For binary product transitions and separable
	personalization, we show that each exact TT rank of the PageRank
	vector equals the smaller of the numbers of distinct products of local
	eigenvalues on the two sides of the corresponding cut. This gives sharp
	ranks in the homogeneous case, and examples with maximal ranks although
	the transition matrix is a single Kronecker product.
	\item We show that the exact ranks can be much larger than
	the ranks needed for an accurate approximation. For a fixed damping
	factor and accuracy, truncating the Neumann series gives approximation
	ranks independent of the number of modes, as observed for CP ranks in
	network alignment \cite{KolliasMohammadiGrama2012,NassarEtAl2018}.
	Replacing the tail of the series by the stationary distribution gives
	positive, normalized approximations with bounds uniform in the damping
	factor under a local mixing assumption; this matters since PageRank
	becomes ill-conditioned as the damping factor approaches one
	\cite{SerraCapizzano2005}. In the homogeneous binary case,
	we also construct a positive product decomposition with minimal CP
	rank.
	\item We derive exact and approximate rank bounds for a
	two-block multilayer model, and extend the homogeneous bound to
	arbitrary local mode sizes with a Krylov-space argument.
	\item We test rounded QTT power iteration and two-site MALS on product and multilayer models, and compare
	them with sparse, product-action and symmetry-reduced solvers, using
	residual-based error bounds and repeated timings. For a heterogeneous
	product chain with $2^{32}$ states, where no symmetry reduction is
	available, the exact middle rank is $65536$, whereas MALS computes an
	approximation of maximal TT rank eight with an $\ell_1$ error bound
	below $10^{-10}$.
\end{enumerate}

The paper is organized as follows.
Section~\ref{sec:tt-prelim} introduces the TT and QTT formats, and
Section~\ref{sec:operators} gives TT representations of structured PageRank
operators. Section~\ref{sec:solution-ranks} contains the exact and
approximate TT ranks of the PageRank vector. Section~\ref{sec:solvers}
describes the tensor solvers for the PageRank system, and
Section~\ref{sec:symmetry} the symmetry reduction for homogeneous models,
which we use as a reference. Section~\ref{sec:experiments} reports the
two numerical experiments, including solver diagnostics and positive
constructions. Section~\ref{sec:discussion} discusses the results, and
Section~\ref{sec:conclusion} concludes.

\section{Tensor-train and quantized tensor-train preliminaries}
\label{sec:tt-prelim}

A tensor of order $d$ is an array
$\mathcal{X}\in\R^{n_1\times\cdots\times n_d}$ with entries
$\mathcal{X}(i_1,\ldots,i_d)$, $1\le i_k\le n_k$; the index $i_k$ refers to
the $k$th mode \cite{KoldaBader2009}. With $N=\prod_{k=1}^{d}n_k$, we identify
a vector $x\in\R^N$ with a tensor of order $d$, the last index varying
fastest, which is the ordering of the Kronecker product. With this convention,
\begin{equation}
	(x_1\otimes\cdots\otimes x_d)(i_1,\ldots,i_d)=x_1(i_1)\cdots x_d(i_d),
	\qquad x_k\in\R^{n_k},
	\label{eq:kron-entries}
\end{equation}
and for matrices $A_k\in\R^{n_k\times n_k}$ the mixed-product property gives
\begin{equation}
	(A_1\otimes\cdots\otimes A_d)(x_1\otimes\cdots\otimes x_d)
	=(A_1x_1)\otimes\cdots\otimes(A_dx_d).
	\label{eq:mixed-product}
\end{equation}
A tensor of the form \eqref{eq:kron-entries} is called separable, and the CP
rank of a tensor is the smallest number of separable tensors whose sum equals
it \cite{KoldaBader2009}. For $1\le k<d$, the $k$th unfolding of $x$ is the
$(n_1\cdots n_k)\times(n_{k+1}\cdots n_d)$ matrix with rows indexed by
$(i_1,\ldots,i_k)$ and columns indexed by $(i_{k+1},\ldots,i_d)$
\cite{Oseledets2011}. Finally, for a subspace $W\subseteq\R^n$,
$\mathrm{Sym}^k(W)$ denotes the space of symmetric tensors of order $k$
spanned by $w\otimes\cdots\otimes w$, $w\in W$.

A TT representation of $x\in\R^N$ \cite{Oseledets2011} has
the form
\begin{equation}
	x(i_1,\ldots,i_d)
	=\core{1}(i_1)\core{2}(i_2)\cdots\core{d}(i_d),
	\label{eq:tt-vector}
\end{equation}
where
\begin{equation}
	\core{k}(i_k)\in\R^{r_{k-1}\times r_k},
	\qquad r_0=r_d=1.
\end{equation}
The numbers $r_k$ are the TT ranks of the representation,
and we denote by $r_k(x)$ the smallest possible $k$th TT rank. If $n_k\le n$
and $r_k\le r$, storage is $\bigO(dnr^2)$ instead of $\bigO(N)$.

A matrix $M\in\R^{N\times N}$ is represented as a TT matrix (or MPO)
\cite{Oseledets2010} by pairing row and column
indices,
\begin{equation}
	M(i_1,\ldots,i_d;j_1,\ldots,j_d)
	=\core{1}(i_1,j_1)\cdots\core{d}(i_d,j_d),
	\label{eq:tt-matrix}
\end{equation}
with
\begin{equation}
	\core{k}\in
	\R^{R_{k-1}\times n_k\times n_k\times R_k}.
\end{equation}
For $n_k\le n$ and $R_k\le R$, storage is $\bigO(dn^2R^2)$.
When no confusion arises, we also write $r_k(M)$ for the
smallest possible TT ranks $R_k$ of a TT matrix.

In the QTT case, $N=2^d$ and $n_k=2$, so that vector and
matrix storage are logarithmic in $N$ when the ranks remain bounded
\cite{Oseledets2010,Khoromskij2011}.

For any tensor $x$, the minimal TT rank $r_k(x)$ equals the
matrix rank of the $k$th unfolding of $x$ \cite{Oseledets2011}. The
corresponding statement for TT matrices is obtained after pairing each
$(i_k,j_k)$ as a single mode.

Let $M\in\R^{N\times N}$ with $N=n^d$, tensorized as in
\eqref{eq:tt-matrix}. An exact TT-matrix representation always exists, and
since the $k$th unfolding has $n^{2k}$ rows and $n^{2(d-k)}$ columns, its
minimal ranks satisfy
\begin{equation}
	R_k\le
	\min\{n^{2k},n^{2(d-k)}\}
	=n^{2\min(k,d-k)},
	\label{eq:worst-rank}
\end{equation}
with equality for generic matrices, since a rank deficiency of an unfolding
is a polynomial condition on the entries of $M$. In the binary QTT case,
the middle rank can therefore be of order $N$. This is the main limitation of
QTT for graphs: an arbitrary adjacency or transition matrix may have no useful
QTT compression, and a sparse matrix may have large TT ranks.

In the following lemma we recall some important elementary TT-rank arithmetic.

\begin{lemma}
	\label{lem:rank-arithmetic}
	For TT vectors $u,w$ and TT matrices $M,M'$ on the same mode ordering,
	\begin{align}
		r_k(u+w) &\le r_k(u)+r_k(w),\\
		r_k(M+M') &\le r_k(M)+r_k(M'),\\
		r_k(MM')  &\le r_k(M)r_k(M'),\\
		r_k(Mu)   &\le r_k(M)r_k(u),\\
		r_k(uw^T) &\le r_k(u)r_k(w),\\
		r_k(M^T) &= r_k(M),\\
		r_k(\one_N)&=1.
	\end{align}
\end{lemma}

These bounds follow directly from the core constructions in \cite{Oseledets2011}.

An outer product $uw^T$ has ordinary matrix rank one, but its TT-matrix ranks
are bounded by $r_k(u)r_k(w)$. In particular, the TT-matrix
ranks of the teleportation term $v\one^T$ are equal to the TT ranks of $v$, so
this term has TT rank one if and only if $v$ is separable. The same
observation applies to the dangling correction $v\one_{\mathcal D}^T$, whose
TT-matrix ranks are bounded by $r_k(v)r_k(\one_{\mathcal D})$.

\section{TT representations of structured PageRank operators}
\label{sec:operators}

\subsection{Sums of Kronecker products}
The following proposition gives an exact representation of a sum of Kronecker products.
\begin{proposition}
	\label{prop:sum-kron}
	Let
	\begin{equation}
		M=\sum_{\ell=1}^{R}w_\ell
		\bigotimes_{k=1}^{d}M_{\ell}^{(k)},
		\qquad M_{\ell}^{(k)}\in\R^{n_k\times n_k}.
		\label{eq:sum-kron}
	\end{equation}
	Then $M$ has an exact TT-matrix representation with
	\begin{equation}
		r_k(M)\le R,\qquad k=1,\ldots,d-1.
	\end{equation}
\end{proposition}

\begin{proof}
	For $d=1$, take the single core $M$. For $d\ge2$, set
	\begin{align*}
		\core{1}(i_1,j_1)
		&=\begin{bmatrix}
			w_1M_1^{(1)}(i_1,j_1)&\cdots&w_RM_R^{(1)}(i_1,j_1)
		\end{bmatrix},\\
		\core{k}(i_k,j_k)
		&=\diag\!\left(M_1^{(k)}(i_k,j_k),\ldots,M_R^{(k)}(i_k,j_k)\right),
		\quad 2\le k<d,\\
		\core{d}(i_d,j_d)
		&=\begin{bmatrix}M_1^{(d)}(i_d,j_d)\\ \vdots\\ M_R^{(d)}(i_d,j_d)\end{bmatrix}.
	\end{align*}
	Then
	\[
	\core{1}(i_1,j_1)\cdots\core{d}(i_d,j_d)
	=\sum_{\ell=1}^R w_\ell\prod_{k=1}^d M_\ell^{(k)}(i_k,j_k)
	=M(i_1,\ldots,i_d;j_1,\ldots,j_d),
	\]
	with every internal bond of size $R$ \cite{Oseledets2011}.
\end{proof}

Now we give a result about the stochasticity of convex Kronecker mixtures
\cite{Plateau1985,Stewart1994}.
\begin{lemma}
	\label{lem:stochastic-kron}
	Assume that every $P_{\ell}^{(k)}$ is nonnegative and column-stochastic and
	that $w_\ell\ge0$, $\sum_{\ell=1}^{R}w_\ell=1$. Then
	\begin{equation}
		P=\sum_{\ell=1}^{R}w_\ell
		\bigotimes_{k=1}^{d}P_{\ell}^{(k)}
	\end{equation}
	is column-stochastic.
\end{lemma}

\begin{proof}
	Nonnegativity gives $P\ge0$. By the mixed-product property,
	\begin{align*}
		\one_N^TP
		&=\sum_{\ell=1}^R w_\ell
		\bigotimes_{k=1}^d(\one_{n_k}^TP_\ell^{(k)})\\
		&=\sum_{\ell=1}^R w_\ell\bigotimes_{k=1}^d\one_{n_k}^T
		=\left(\sum_{\ell=1}^R w_\ell\right)\one_N^T
		=\one_N^T.
	\end{align*}
\end{proof}

Each Kronecker term is the transition matrix of $d$
independent chains updated simultaneously \cite{Plateau1985}, and the convex
combination selects one of these dynamics at random at each step.

\subsection{Dangling nodes and the Google matrix}

The models of Section~\ref{sec:experiments} have no dangling
nodes. We nevertheless treat the general case, to show that the TT framework
applies to graph-normalized matrices $P$ with dangling columns. Let the substochastic matrix
$P$ in \eqref{eq:P-substochastic} have TT-matrix ranks bounded by $R_k$, let
$v$ have TT ranks $r_k(v)$, and let $\one_{\mathcal D}$ have TT ranks $r_k(\one_{\mathcal D})$. From
\eqref{eq:dangling}--\eqref{eq:google},
\begin{equation}
	G=\alpha P+v\bigl(\alpha\one_{\mathcal D}+(1-\alpha)\one\bigr)^T.
	\label{eq:google-combined}
\end{equation}
The following bound is a direct consequence of
Lemma~\ref{lem:rank-arithmetic}.
\begin{proposition}
	\label{prop:google-rank}
	The TT-matrix ranks of $G$ satisfy
	\begin{equation}
		r_k(G)
		\le
		R_k+r_k(v)\bigl(r_k(\one_{\mathcal D})+1\bigr).
		\label{eq:google-rank}
	\end{equation}
	In particular, if there are no dangling nodes and $v$ is separable, then
	$r_k(G)\le R_k+1$.
\end{proposition}

\begin{proof}
	Lemma~\ref{lem:rank-arithmetic} gives
	\begin{align*}
		r_k(G)
		&\le r_k(P)+r_k\!\left(v[\alpha\one_{\mathcal D}+(1-\alpha)\one]^T\right)\\
		&\le R_k+r_k(v)\,r_k\!\left(\alpha\one_{\mathcal D}+(1-\alpha)\one\right)\\
		&\le R_k+r_k(v)\bigl(r_k(\one_{\mathcal D})+1\bigr).
	\end{align*}
	If $\mathcal D=\emptyset$ and $v$ is separable,
	\[
	G=\alpha P+(1-\alpha)v\one^T,
	\qquad r_k(G)\le R_k+1.
	\]
\end{proof}
Since $\one_{\mathcal D}=\one-P^T\one$, Lemma~\ref{lem:rank-arithmetic} also gives
$r_k(\one_{\mathcal D})\le1+R_k$. Hence the ranks of the dangling indicator
are controlled by those of $P$. For separable $v$, \eqref{eq:google-rank}
implies $r_k(G)\le2R_k+2$.

\begin{proposition}
	\label{prop:dangling-elimination}
	When the same probability vector $v$ is used for teleportation and dangling
	redistribution, let $y=(I-\alpha P)^{-1}v$. Then
	\begin{equation}
		x=\frac{y}{\one^Ty}.
		\label{eq:dangling-normalization}
	\end{equation}
	For an approximation $\widehat y$ with $s=\one^T\widehat y>0$, set
	$e=v-(I-\alpha P)\widehat y$ and $\widehat x=\widehat y/s$. Then
	\begin{align}
		(I-\alpha\widetilde P)\widehat x-(1-\alpha)v
		&=\frac{(v\one^T-I)e}{s},\\
		\norm{x-\widehat x}_1
		&\le\frac{2\norm{e}_1}{(1-\alpha)s}.
		\label{eq:dangling-error}
	\end{align}
\end{proposition}

\begin{proof}
	Set $B=I-\alpha P$ and $\widetilde B=I-\alpha\widetilde P$.
	Since $\one^TP=\one^T-\one_{\mathcal D}^T$,
	\[
	y=\sum_{t\ge0}\alpha^tP^tv\ge v\ge0,
	\qquad s_0:=\one^Ty\ge1,
	\qquad (1-\alpha)s_0+\alpha \one_{\mathcal D}^Ty=1.
	\]
	Consequently,
	\[
	\widetilde B\frac{y}{s_0}
	=\frac{v-\alpha v\one_{\mathcal D}^Ty}{s_0}=(1-\alpha)v,
	\qquad x=\frac{y}{s_0}.
	\]
	For $B\widehat y=v-e$ and $s=\one^T\widehat y>0$,
	\begin{align*}
		(1-\alpha)s+\alpha \one_{\mathcal D}^T\widehat y&=1-\one^Te,\\
		\widetilde B\widehat x-(1-\alpha)v
		&=\frac{v-e-\alpha v\one_{\mathcal D}^T\widehat y-(1-\alpha)sv}{s}
		=\frac{(v\one^T-I)e}{s}.
	\end{align*}
	Finally,
	\[
	\norm{\widetilde B^{-1}}_1\le\sum_{t\ge0}\alpha^t=\frac1{1-\alpha},
	\qquad \norm{v\one^T-I}_1\le\norm{v}_1+1=2,
	\]
	\[
	\norm{x-\widehat x}_1
	\le\frac{\norm{\widetilde B^{-1}}_1\norm{v\one^T-I}_1\norm{e}_1}{s}
	\le\frac{2\norm{e}_1}{(1-\alpha)s}.
	\]
\end{proof}

The normalization formula \eqref{eq:dangling-normalization} is classical
\cite{IpsenSelee2008,Gleich2015}; the residual identity and
the error bound \eqref{eq:dangling-error} make it usable with approximate
solutions. In TT form it avoids constructing $v\one_{\mathcal D}^T$: the solved operator
$I-\alpha P$ has ranks at most $R_k+1$, and scalar
normalization preserves all solution ranks. If the dangling
nodes are redistributed according to a vector different from $v$, this
formula no longer applies.

\subsection{Deterministic Kronecker graphs}

We use the deterministic Kronecker graph model of \cite{LeskovecEtAl2010};
the stochastic version samples each edge independently, with probabilities
given by a Kronecker power of an initiator matrix, and is not considered here.
Let $A_1\in\R^{n\times n}$
be nonnegative with no zero column and define
\begin{equation}
	A=A_1^{\otimes d},
	\qquad N=n^d.
	\label{eq:kron-adjacency}
\end{equation}
Set
\begin{equation}
	D_1=\diag(A_1^T\one_n),
	\qquad
	P_1=A_1D_1^{-1}.
	\label{eq:P1}
\end{equation}

\begin{proposition}
	\label{prop:kron-normalization}
	For $A$ in \eqref{eq:kron-adjacency},
	\begin{equation}
		D=\diag(A^T\one_N)=D_1^{\otimes d},
	\end{equation}
	and hence
	\begin{equation}
		P=AD^{-1}=P_1^{\otimes d}.
		\label{eq:kron-P}
	\end{equation}
	Therefore $P$ is column-stochastic and has TT-matrix rank one.
\end{proposition}

\begin{proof}
	The mixed-product and diagonal identities give
	\begin{align*}
		A^T\one_N&=(A_1^T\one_n)^{\otimes d},\\
		D&=\diag\!\left((A_1^T\one_n)^{\otimes d}\right)=D_1^{\otimes d},\\
		P&=A_1^{\otimes d}(D_1^{-1})^{\otimes d}
		=(A_1D_1^{-1})^{\otimes d}=P_1^{\otimes d}.
	\end{align*}
	Moreover,
	\[
	P_1\ge0,\qquad \one_n^TP_1=(A_1^T\one_n)^TD_1^{-1}=\one_n^T.
	\]
	Thus $P$ is column-stochastic by Lemma~\ref{lem:stochastic-kron},
	with scalar MPO cores $\core{k}(i_k,j_k)=P_1(i_k,j_k)$.
\end{proof}

For two factors, this observation underlies IsoRank
\cite{SinghXuBerger2008}, where PageRank is computed on the Kronecker product
of two graphs with transition probabilities given by products of inverse
degrees.

\begin{corollary}
	\label{cor:linear-operator-rank}
	Under the assumptions of Proposition~\ref{prop:kron-normalization},
	\begin{equation}
		B:=I-\alpha P
		=I_n^{\otimes d}-\alpha P_1^{\otimes d}
		\label{eq:B-kron}
	\end{equation}
	has TT-matrix ranks at most two. If the personalization is separable,
	$v=v_1\otimes\cdots\otimes v_d$, then the right-hand side
	$(1-\alpha)v$ has TT rank one.
\end{corollary}

\begin{proof}
	By Lemma~\ref{lem:rank-arithmetic},
	\[
	r_k(B)\le r_k(I_n^{\otimes d})+r_k(P_1^{\otimes d})=2,
	\qquad r_k((1-\alpha)v)=r_k(v)=1.
	\]
\end{proof}

\begin{remark}
	When solving \eqref{eq:linsys}, it is unnecessary to form the Google matrix
	explicitly. For a Kronecker graph without dangling nodes, we
	have $\widetilde P=P$, and the relevant operator is $B=I-\alpha P$, whose rank
	bound in Corollary~\ref{cor:linear-operator-rank} is independent of the
	personalization vector.
\end{remark}

For uniform personalization, $v=N^{-1}\one_N$, the Google matrix itself also
has TT-matrix ranks at most two:
\begin{equation}
	G=\alpha P_1^{\otimes d}+(1-\alpha)S_1^{\otimes d},
	\qquad
	S_1=\frac{1}{n}\one_n\one_n^T.
	\label{eq:kron-google}
\end{equation}

Let $P_A$ and $P_T$ be column-stochastic transitions on spatial and layer
state spaces of sizes $N_A$ and $N_T$. With layer coordinates varying fastest,
\begin{equation}
	P_{\mathrm{multi}}
	=\beta\,P_A\otimes I_{N_T}
	+(1-\beta)\,I_{N_A}\otimes P_T,
	\qquad \beta\in[0,1],
	\label{eq:multilayer-P}
\end{equation}
is column-stochastic by Lemma~\ref{lem:stochastic-kron}.
At each step, the walker moves in the spatial block with
probability $\beta$ and in the layer block with probability $1-\beta$. This
is the discrete-time analogue of the tensor sum $A\otimes I+I\otimes B$, which
describes independent components in continuous time \cite{Plateau1985}. If
each block is a product of local transitions, Proposition~\ref{prop:sum-kron}
gives TT-matrix ranks at most two for $P_{\mathrm{multi}}$
and three for $I-\alpha P_{\mathrm{multi}}$. The model updates one block at a
time and is specified directly as a Markov operator, without a subsequent
normalization of a supra-adjacency matrix
\cite{DeDomenicoEtAl2013,KivelaEtAl2014}.

\section{Exact and approximate TT ranks of the PageRank vector}
\label{sec:solution-ranks}

Throughout this section, $P$ is column-stochastic and $v$ is a probability
vector. We first consider $d\ge2$ product factors and personalization,
\begin{equation}
	P=\bigotimes_{j=1}^dP_j,\qquad
	v=\bigotimes_{j=1}^dv_j,\qquad
	P_j\in\R^{n_j\times n_j},\quad \one^Tv_j=1,\quad v_j\ge0.
	\label{eq:kron-solution-assumption}
\end{equation}
All errors are measured in the $\ell_1$ norm on $\R^N$, and
each rank bound holds simultaneously at every cut for the same
approximation.

\subsection{Dimension-independent approximation}
We start with the Neumann approximation.
\begin{theorem}
	\label{thm:eps-rank}
	Under \eqref{eq:kron-solution-assumption}, the truncation
	\begin{equation}
		x_K=(1-\alpha)\sum_{t=0}^{K-1}\alpha^t
		\bigotimes_{j=1}^d(P_j^tv_j),\qquad K\ge1,
		\label{eq:neumann-truncation}
	\end{equation}
	satisfies $r_k(x_K)\le K$ and $\norm{x-x_K}_1=\alpha^K$.
	Thus, for $0<\eps<1$, ranks at most
	\begin{equation}
		K_\eps=\left\lceil\frac{\log\eps}{\log\alpha}\right\rceil
		\label{eq:eps-rank}
	\end{equation}
	suffice for error $\eps$, independently of the number of modes.
	The normalized vector $\widehat x_K=x_K/(1-\alpha^K)$ is a probability
	vector with the same rank bound and error at most $2\alpha^K$.
\end{theorem}

\begin{proof}
	The Neumann series and the mixed-product property give
	\begin{equation}
		x=(1-\alpha)\sum_{t\ge0}\alpha^tP^tv,\qquad
		P^tv=\bigotimes_{j=1}^d(P_j^tv_j).
		\label{eq:neumann}
	\end{equation}
	Since $P_j^tv_j\ge0$ and $\one^TP_j^tv_j=1$,
	\begin{align*}
		r_k(x_K)&\le\sum_{t=0}^{K-1}r_k(P^tv)=K,\\
		\norm{x-x_K}_1
		&=(1-\alpha)\sum_{t=K}^{\infty}\alpha^t\one^TP^tv=\alpha^K,\\
		\one^Tx_K&=(1-\alpha)\sum_{t=0}^{K-1}\alpha^t=1-\alpha^K.
	\end{align*}
	Hence $\alpha^K\le\eps$ for $K\ge\lceil\log\eps/\log\alpha\rceil$.
	For $\widehat x_K=x_K/(1-\alpha^K)$,
	\[
	\widehat x_K\ge0,\quad \one^T\widehat x_K=1,\quad
	r_k(\widehat x_K)=r_k(x_K),\quad
	\norm{\widehat x_K-x_K}_1
	=\frac{\alpha^K}{1-\alpha^K}\norm{x_K}_1=\alpha^K,
	\]
	\[
	\norm{x-\widehat x_K}_1
	\le\norm{x-x_K}_1+\norm{x_K-\widehat x_K}_1\le2\alpha^K.
	\]
\end{proof}

For local mode sizes bounded by $n$, the approximation uses at most
$\bigO(dnK_\eps^2)$ TT coefficients. At fixed damping and accuracy this is
linear in the number of modes, without requiring identical local factors.
For CP ranks, the same observation underlies the low-rank
algorithms for network alignment in
\cite{KolliasMohammadiGrama2012,NassarEtAl2018}.

\subsection{Exact binary ranks}

Write each binary transition as
\begin{equation}
	P_j=\begin{pmatrix}a_j&b_j\\1-a_j&1-b_j\end{pmatrix},\qquad
	\mu_j=a_j-b_j,\qquad
	\pi_j=\frac{1}{1-\mu_j}\begin{pmatrix}b_j\\1-a_j\end{pmatrix}.
	\label{eq:binary-local}
\end{equation}
For $\mu_j\ne1$, $\pi_j$ is stationary and
\begin{equation}
	\nu_j=v_j-\pi_j,\qquad P_j^tv_j=\pi_j+\mu_j^t\nu_j.
	\label{eq:local-evolution}
\end{equation}
If $\nu_j\ne0$, the local basis $[\pi_j,\nu_j]$ is invertible: its two
columns have component sums $1$ and $0$, respectively. Define
\begin{align}
	\Lambda_L(k)&=\left\{\prod_{j\in S}\mu_j:S\subseteq\{1,\ldots,k\}\right\},
	\\
	\Lambda_R(k)&=\left\{\prod_{j\in S}\mu_j:S\subseteq\{k+1,\ldots,d\}\right\}.
	\label{eq:subset-products}
\end{align}
These are sets of distinct values; the empty product is $1$.

\begin{theorem}
	\label{thm:spectral-product}
	Assume \eqref{eq:kron-solution-assumption} with binary factors,
	$\mu_j\ne1$, and $\nu_j\ne0$ for every mode. Then
	\begin{equation}
		r_k(x)=\min\{|\Lambda_L(k)|,|\Lambda_R(k)|\},
		\qquad 1\le k<d.
		\label{eq:spectral-rank}
	\end{equation}
\end{theorem}

\begin{proof}
	In the invertible local bases $U_j=[\pi_j,\nu_j]$,
	\begin{equation}
		x=\sum_{S\subseteq\{1,\ldots,d\}}
		\frac{1-\alpha}{1-\alpha\prod_{j\in S}\mu_j}
		\bigotimes_{j=1}^d y_j^S,\qquad
		y_j^S=\begin{cases}\nu_j,&j\in S,\\\pi_j,&j\notin S.\end{cases}
		\label{eq:heterogeneous-expansion}
	\end{equation}
	Indeed, $|\alpha\prod_{j\in S}\mu_j|\le\alpha<1$ permits summation
	of each geometric series in \eqref{eq:neumann}.
	At cut $k$, let $C_k$ be the coefficient unfolding. Then
	\[
	x^{\langle k\rangle}
	=\left(\bigotimes_{j\le k}U_j\right)C_k
	\left(\bigotimes_{j>k}U_j\right)^T,
	\qquad r_k(x)=\rank C_k.
	\]
	Deleting duplicate rows and columns preserves rank and gives
	\[
	H=\left[\frac{1-\alpha}{1-\alpha uw}\right]_{
		u\in\Lambda_L(k),\,w\in\Lambda_R(k)},\qquad \rank C_k=\rank H.
	\]
	For distinct nodes $u_1,\ldots,u_r$ and $w_1,\ldots,w_r$,
	the Cauchy determinant identity is
	\begin{equation}
		\det\left[\frac{1-\alpha}{1-\alpha u_iw_j}\right]_{i,j=1}^r
		=\frac{(1-\alpha)^r\alpha^{r(r-1)/2}
			\prod_{i<j}(u_i-u_j)(w_i-w_j)}
		{\prod_{i,j}(1-\alpha u_iw_j)}.
		\label{eq:cauchy-determinant}
	\end{equation}
	For $u_i\ne0$, use
	\[
	\frac{1-\alpha}{1-\alpha u_iw_j}
	=\frac{1-\alpha}{\alpha u_i}\frac1{\xi_i-w_j},
	\qquad \xi_i=(\alpha u_i)^{-1}.
	\]
	The identity extends to a zero node by continuity. Since
	\[
	1-\alpha u_iw_j\ge1-\alpha>0,
	\qquad \prod_{i<j}(u_i-u_j)(w_i-w_j)\ne0,
	\]
	every square minor of $H$ is nonzero. Taking
	$r=\min\{|\Lambda_L(k)|,|\Lambda_R(k)|\}$ proves
	$r_k(x)=\rank H=r$.
\end{proof}

A mode with $v_j=\pi_j$, or with $P_j=I_2$, contributes a fixed product
factor and can be removed before applying the theorem. Repeated products
are counted only once; zero and negative products require no additional
assumption.
\begin{corollary}
	\label{cor:binary-expansion}
	Let $P=P_0^{\otimes d}$ and $v=v_0^{\otimes d}$, with binary $P_0$,
	$\mu=a-b$ as in \eqref{eq:binary-local}, $\mu\ne1$,
	stationary vector $\pi_0$, and $\nu=v_0-\pi_0$.
	Define
	\[
	E_j^{(d)}=\sum_{\substack{S\subseteq\{1,\ldots,d\}\\|S|=j}}
	\bigotimes_{\ell=1}^d y_\ell^S,\qquad
	y_\ell^S=\begin{cases}\nu,&\ell\in S,\\\pi_0,&\ell\notin S.\end{cases}
	\]
	Then
	\begin{equation}
		x=(1-\alpha)\sum_{j=0}^d\frac{E_j^{(d)}}{1-\alpha\mu^j}.
		\label{eq:closed-form-x}
	\end{equation}
	If $\nu\ne0$ and $0<|\mu|<1$, the exact TT ranks are
	\begin{equation}
		r_k(x)=\min(k+1,d-k+1),\qquad
		\max_k r_k(x)=\lfloor d/2\rfloor+1.
		\label{eq:exact-rank-bound}
	\end{equation}
	For nonstationary personalization, $\mu=0$ or $\mu=-1$ gives rank two
	at every nontrivial cut. Stationary personalization gives rank one.
	Separately, when $\mu=1$, $P_0=I_2$ and $x=v$ has rank one; the formula
	for $\pi_0$ in \eqref{eq:binary-local} is not used in this case.
\end{corollary}

\begin{proof}
	For homogeneous factors, $\prod_{j\in S}\mu_j=\mu^{|S|}$; hence
	\eqref{eq:heterogeneous-expansion} becomes
	\[
	x=(1-\alpha)\sum_{j=0}^d\frac{1}{1-\alpha\mu^j}
	\sum_{|S|=j}\bigotimes_{\ell=1}^d y_\ell^S
	=(1-\alpha)\sum_{j=0}^d\frac{E_j^{(d)}}{1-\alpha\mu^j}.
	\]
	For $\nu\ne0$, Theorem~\ref{thm:spectral-product} gives
	\[
	r_k(x)=\min\!\left\{
	\bigl|\{1,\mu,\ldots,\mu^k\}\bigr|,
	\bigl|\{1,\mu,\ldots,\mu^{d-k}\}\bigr|\right\}.
	\]
	For every $\ell\ge1$,
	\[
	\bigl|\{1,\mu,\ldots,\mu^\ell\}\bigr|
	=\begin{cases}\ell+1,&0<|\mu|<1,\\2,&\mu\in\{0,-1\},\end{cases}
	\]
	where $\mu^0=1$. Finally,
	\[
	\nu=0\ \Longrightarrow\ Pv=v\ \Longrightarrow\ x=v,
	\qquad
	\mu=1\ \Longrightarrow\ P_0=I_2\ \Longrightarrow\ x=v.
	\]
\end{proof}

The maximal solution ranks for a Kronecker-product transition matrix are given in the following result.
\begin{corollary}
	\label{cor:maximal-solution-rank}
	Let $p_1,\ldots,p_d$ be distinct primes, $\mu_j=1/p_j$,
	$\pi_0=(3/4,1/4)^T$, and $v_j=(1/2,1/2)^T$. Set
	\[
	P_j=\pi_0\one^T+\mu_j(I_2-\pi_0\one^T).
	\]
	Then every local transition is strictly positive, $P$ has
	TT-matrix rank one, $I-\alpha P$ has
	TT-matrix ranks at most two, and
	\begin{equation}
		r_k(x)=2^{\min(k,d-k)}.
		\label{eq:maximal-solution-rank}
	\end{equation}
\end{corollary}

\begin{proof}
	Since $0<\mu_j<1$ and $\pi_0>0$,
	\[
	P_j=\mu_jI_2+(1-\mu_j)\pi_0\one^T>0,
	\quad \one^TP_j=\one^T,
	\quad P_j\pi_0=\pi_0,
	\quad v_j-\pi_0=(-1/4,1/4)^T\ne0.
	\]
	Unique prime factorization gives
	\[
	\prod_{j\in S}p_j^{-1}=\prod_{j\in T}p_j^{-1}
	\quad\Longleftrightarrow\quad S=T.
	\]
	Thus $|\Lambda_L(k)|=2^k$, $|\Lambda_R(k)|=2^{d-k}$, and
	\[
	r_k(P)=1,\qquad r_k(I-\alpha P)\le2,\qquad
	r_k(x)=\min(2^k,2^{d-k})
	\]
	by Lemma~\ref{lem:rank-arithmetic} and Theorem~\ref{thm:spectral-product}.
\end{proof}

Since the $k$th unfolding of a vector with binary modes has
size $2^k\times2^{d-k}$, the ranks \eqref{eq:maximal-solution-rank} are the
largest possible. Theorem~\ref{thm:eps-rank} still applies to these
maximal-exact-rank examples. Thus exact solution rank and fixed-accuracy
compression are different properties, even when the
transition matrix has TT-matrix rank one.

\subsection{Positive approximations from local mixing}

Assume now binary factors as in \eqref{eq:binary-local} with $|\mu_j|<1$, allowing stationary personalization in individual
modes. Put $\pi=\bigotimes_j\pi_j$, $c_j=\norm{v_j-\pi_j}_1$, and
\begin{equation}
	z_K=(1-\alpha)\sum_{t=0}^{K-1}\alpha^tP^tv+\alpha^K\pi,\qquad K\ge0.
	\label{eq:stationary-tail}
\end{equation}
The first sum is empty for $K=0$.

The next theorem bounds the stationary-tail approximation.
\begin{theorem}
	\label{thm:stationary-tail}
	The vector $z_K$ is a probability vector with $r_k(z_K)\le K+1$ and
	\begin{equation}
		\norm{x-z_K}_1\le
		(1-\alpha)\sum_{j=1}^d
		\frac{c_j(\alpha|\mu_j|)^K}{1-\alpha|\mu_j|}.
		\label{eq:mixing-bound}
	\end{equation}
	If $|\mu_j|\le\rho<1$ and $C=\sum_jc_j$, then
	\begin{equation}
		\norm{x-z_K}_1
		\le C\frac{1-\alpha}{1-\alpha\rho}(\alpha\rho)^K
		\le C\rho^K.
		\label{eq:uniform-mixing}
	\end{equation}
	For $0<\rho<1$ and $C>0$, error at most $\eps$ therefore follows from
	\begin{equation}
		K=\max\left\{0,
		\left\lceil\frac{\log(C/\eps)}{\log(1/\rho)}\right\rceil\right\},
		\label{eq:uniform-K}
	\end{equation}
	uniformly over $0<\alpha<1$.
\end{theorem}

\begin{proof}
	Every $P^tv$ and $\pi$ is a product probability vector, so
	\[
	z_K\ge0,\qquad
	\one^Tz_K=(1-\alpha)\sum_{t=0}^{K-1}\alpha^t+\alpha^K=1,
	\qquad r_k(z_K)\le K+1.
	\]
	For probability vectors $a_j,b_j$, telescoping gives
	\[
	\bigotimes_{j=1}^da_j-\bigotimes_{j=1}^db_j
	=\sum_{j=1}^d
	\left(\bigotimes_{i<j}a_i\right)\otimes(a_j-b_j)
	\otimes\left(\bigotimes_{i>j}b_i\right).
	\]
	Using $\norm{a\otimes b}_1=\norm{a}_1\norm{b}_1$ and
	\eqref{eq:local-evolution},
	\[
	\norm{P^tv-\pi}_1
	\le\sum_{j=1}^d\norm{P_j^tv_j-\pi_j}_1
	=\sum_{j=1}^dc_j|\mu_j|^t.
	\]
	Consequently,
	\begin{align*}
		x-z_K&=(1-\alpha)\sum_{t=K}^{\infty}\alpha^t(P^tv-\pi),\\
		\norm{x-z_K}_1
		&\le(1-\alpha)\sum_{j=1}^dc_j
		\sum_{t=K}^{\infty}(\alpha|\mu_j|)^t
		=(1-\alpha)\sum_{j=1}^d
		\frac{c_j(\alpha|\mu_j|)^K}{1-\alpha|\mu_j|}\\
		&\le C\frac{1-\alpha}{1-\alpha\rho}(\alpha\rho)^K
		\le C\rho^K.
	\end{align*}
	For $0<\rho<1$, $C>0$, and $\eps>0$,
	\[
	K\ge\max\!\left\{0,
	\left\lceil\frac{\log(C/\eps)}{\log(1/\rho)}\right\rceil\right\}
	\quad\Longrightarrow\quad C\rho^K\le\eps.
	\]
\end{proof}

Here $0^0=1$ when $K=0$. If $C=0$, $x=\pi$ is rank one; if every
$\mu_j=0$, $K=1$ gives an exact rank-at-most-two representation.
For fixed $\rho<1$, $C\le2d$ gives ranks
$\bigO(\log d+\log(1/\eps))$ uniformly in damping and without homogeneous
factors. At fixed $\alpha$, Theorem~\ref{thm:eps-rank} instead gives a
dimension-independent bound. Both constructions are available, whereas
generic TT rounding need not preserve positivity. The uniformity in
$\alpha$ matters because PageRank becomes ill-conditioned as $\alpha$
approaches one \cite{SerraCapizzano2005}. More precisely, the ill-conditioning grows with
	the matrix dimension while it is uniformly bounded with respect to $\alpha$ \cite[p. 3142, item 6.]{C-SSC}. Finally,
	the analytic behavior with respect to $\alpha$ in a neighborhood of $1$ allows one to give a meaning to the standard PageRank with $\alpha=1$ by taking
	the limit as $\alpha$ tends to $1$, and this limit can be interpreted as a Ces\`aro average \cite[p. 3142, items 4.,5.,7.]{C-SSC}; see \cite{H-SSC} for the complete analysis.

\subsection{A minimal positive product decomposition}

The homogeneous binary solution also admits an exact convex decomposition.
The proof specializes univariate moment and positive binary-tensor methods
\cite{FanNieZhou2018} to the PageRank coefficients.

\begin{theorem}
	\label{thm:positive-decomposition}
	Under the homogeneous assumptions of Corollary~\ref{cor:binary-expansion},
	let $d\ge2$, $0<|\mu|<1$, and $\nu\ne0$. There exist
	$r=\lfloor d/2\rfloor+1$ probability vectors $p_\ell$ and weights
	$w_\ell>0$, $\sum_\ell w_\ell=1$, such that
	\begin{equation}
		x=\sum_{\ell=1}^r w_\ell p_\ell^{\otimes d}.
		\label{eq:positive-decomposition}
	\end{equation}
	No sum of fewer than $r$ arbitrary product tensors represents $x$.
	Hence the ordinary, symmetric, and nonnegative symmetric CP ranks all equal $r$.
\end{theorem}

\begin{proof}
	Set $p(s)=\pi_0+s\nu$ for $s\in\R$. By \eqref{eq:local-evolution},
	$P_0^tv_0=p(\mu^t)$, so the Neumann series gives
	\begin{equation}
		x=\sum_{t\ge0}(1-\alpha)\alpha^t\,p(\mu^t)^{\otimes d}
		=\int p(s)^{\otimes d}\,\mathrm{d}\lambda(s),
		\qquad
		\lambda=\sum_{t\ge0}(1-\alpha)\alpha^t\delta_{\mu^t}.
		\label{eq:measure-form}
	\end{equation}
	The measure $\lambda$ is positive, has total mass one, and, since
	$0<|\mu|<1$, its support $\{\mu^t:t\ge0\}$ is infinite. This support lies
	in $I=[\min(\mu,0),1]$, because $\mu^t\in(0,1]$ when $\mu>0$ and
	$|\mu^t|\le|\mu|$ for $t\ge1$ when $\mu<0$.
	
	Each entry of $p(s)^{\otimes d}$,
	\[
	p(s)^{\otimes d}(i_1,\ldots,i_d)=\prod_{j=1}^d\bigl(\pi_0(i_j)+s\,\nu(i_j)\bigr),
	\]
	is a polynomial in $s$ of degree at most $d$. Since $\lambda$ has infinite
	support, the $r$-point Gauss quadrature rule for $\lambda$ exists
	\cite{Gautschi2004}: there are distinct nodes $s_1,\ldots,s_r$ in the
	convex hull of the support, hence in $I$, and weights $w_\ell>0$ such that
	\[
	\int f\,\mathrm{d}\lambda=\sum_{\ell=1}^r w_\ell f(s_\ell)
	\qquad\text{for every polynomial $f$ of degree at most }2r-1.
	\]
	Since $2r-1=2\lfloor d/2\rfloor+1\ge d$, applying this rule entrywise to
	\eqref{eq:measure-form} gives
	\[
	x=\sum_{\ell=1}^r w_\ell\,p_\ell^{\otimes d},\qquad p_\ell=p(s_\ell).
	\]
	The choice $f=1$ gives $\sum_\ell w_\ell=\lambda(\R)=1$.
	
	It remains to show that each $p_\ell$ is a probability vector. Since
	$\one^T\nu=0$, we have $\one^Tp(s)=\one^T\pi_0=1$ for every $s$. Moreover,
	$p$ is affine and
	\[
	p(1)=v_0\ge0,\qquad p(0)=\pi_0\ge0,\qquad p(\mu)=P_0v_0\ge0.
	\]
	The endpoints of $I$ are $0$ and $1$ when $\mu>0$, and $\mu$ and $1$ when
	$\mu<0$. In both cases $p$ is nonnegative at the endpoints of $I$, hence on
	$I$, and therefore $p_\ell=p(s_\ell)\ge0$.
	
	For minimality, let $x=\sum_{\ell=1}^R u_\ell^{(1)}\otimes\cdots\otimes
	u_\ell^{(d)}$ with arbitrary vectors $u_\ell^{(j)}$. For every $k$, the $k$th
	unfolding of $x$ is a sum of $R$ rank-one matrices, so $R\ge r_k(x)$. With
	$k=\lfloor d/2\rfloor$, Corollary~\ref{cor:binary-expansion} gives
	\[
	r_k(x)=\min\bigl(\lfloor d/2\rfloor+1,\lceil d/2\rceil+1\bigr)
	=\lfloor d/2\rfloor+1=r.
	\]
	Hence $R\ge r$. The decomposition above is symmetric and nonnegative with
	$r$ terms, so the ordinary, symmetric, and nonnegative symmetric CP ranks
	are all equal to $r$.
\end{proof}

Theorem~\ref{thm:positive-decomposition} is an existence result; it does not
address the numerical stability of computing the quadrature nodes and
weights.

\subsection{General local mode sizes}
Now, we give the Krylov-dimension rank bound.
\begin{proposition}
	\label{prop:general-n}
	Let $P=P_0^{\otimes d}$, $v=v_0^{\otimes d}$, with a column-stochastic
	$P_0\in\R^{n\times n}$ and a probability vector $v_0$. Define
	\[
	W=\operatorname{span}\{v_0,P_0v_0,P_0^2v_0,\ldots\},\qquad s=\dim W\le n.
	\]
	Then
	\begin{equation}
		r_k(x)\le\min\left\{\binom{k+s-1}{s-1},
		\binom{d-k+s-1}{s-1}\right\}.
		\label{eq:general-n-rank}
	\end{equation}
	No diagonalizability or simple stationary eigenvalue is required.
\end{proposition}

\begin{proof}
	Write $w_t=P_0^tv_0\in W$ and $\mathcal S_j=\mathrm{Sym}^j(W)$.
	The $K$-term Neumann truncation satisfies
	\[
	x_K^{\langle k\rangle}
	=(1-\alpha)\sum_{t=0}^{K-1}\alpha^t
	w_t^{\otimes k}(w_t^{\otimes(d-k)})^T,
	\]
	so
	\[
	\operatorname{col}(x_K^{\langle k\rangle})\subseteq\mathcal S_k,
	\qquad
	\operatorname{col}((x_K^{\langle k\rangle})^T)\subseteq\mathcal S_{d-k}.
	\]
	Since $x_K\to x$ and the finite-dimensional spaces $\mathcal S_j$ are closed,
	these inclusions also hold for $x$. Thus
	\[
	r_k(x)\le\min\{\dim\mathcal S_k,\dim\mathcal S_{d-k}\}
	=\min\!\left\{\binom{k+s-1}{s-1},\binom{d-k+s-1}{s-1}\right\}.
	\]
\end{proof}

For binary $P_0\ne I_2$ and nonstationary $v_0$, we have $s=2$,
and \eqref{eq:general-n-rank} reduces to the bound $\min(k+1,d-k+1)$, which
is attained when $0<|\mu|<1$ by Corollary~\ref{cor:binary-expansion}.

\subsection{Two-block multilayer ranks}
\label{sec:multilayer-ranks}

Let $P_A=\bigotimes_{j=1}^p A_j$ and $P_T=\bigotimes_{j=1}^q T_j$,
with column-stochastic local factors and product probability vectors
$v_A=\bigotimes_j a_j$, $v_T=\bigotimes_j b_j$.
Set $v=v_A\otimes v_T$ and use $P_{\mathrm{multi}}$ from
\eqref{eq:multilayer-P}. The TT ordering keeps the modes of each block
together; either block order is allowed.

\begin{theorem}[Multilayer approximation]
	\label{thm:multilayer-approximation}
	The $K$-term Neumann truncation for this model satisfies
	\[
	r_k(x_K)\le K,\qquad \norm{x-x_K}_1=\alpha^K,\qquad K\ge1.
	\]
	Its normalization $x_K/(1-\alpha^K)$ has the same rank bound and
	$\ell_1$ error at most $2\alpha^K$.
\end{theorem}

\begin{proof}
	Since $(P_A\otimes I)(I\otimes P_T)=(I\otimes P_T)(P_A\otimes I)$,
	\begin{equation}
		x_K=(1-\alpha)\sum_{\substack{s,t\ge0\\s+t<K}}
		\binom{s+t}{s}(\alpha\beta)^s[\alpha(1-\beta)]^t
		(P_A^sv_A)\otimes(P_T^tv_T).
		\label{eq:multilayer-neumann}
	\end{equation}
	Define
	\[
	A_s=\bigotimes_{j=1}^pA_j^sa_j,\qquad
	T_t=\bigotimes_{j=1}^qT_j^tb_j,\qquad
	\gamma_{st}=(1-\alpha)\binom{s+t}{s}(\alpha\beta)^s
	[\alpha(1-\beta)]^t.
	\]
	At a spatial cut, write $A_s=A_s^L\otimes A_s^R$; at a layer cut,
	write $T_t=T_t^L\otimes T_t^R$. Then, respectively,
	\begin{align*}
		x_K&=\sum_{s=0}^{K-1}A_s^L\otimes
		\left(\sum_{t=0}^{K-1-s}\gamma_{st}A_s^R\otimes T_t\right),\\
		x_K&=\sum_{t=0}^{K-1}
		\left(\sum_{s=0}^{K-1-t}\gamma_{st}A_s\otimes T_t^L\right)
		\otimes T_t^R.
	\end{align*}
	Each unfolding is a sum of at most $K$ rank-one matrices, including
	the block boundary (empty factors equal $1$). Thus $r_k(x_K)\le K$.
	Moreover,
	\[
	x-x_K\ge0,\qquad
	\norm{x-x_K}_1=(1-\alpha)\sum_{n=K}^{\infty}\alpha^n=\alpha^K,
	\]
	\[
	\one^Tx_K=1-\alpha^K,\qquad
	\left\|x-\frac{x_K}{1-\alpha^K}\right\|_1
	\le\alpha^K+\frac{\alpha^K\norm{x_K}_1}{1-\alpha^K}=2\alpha^K.
	\]
	The other block order follows by exchanging $(A,s)$ and $(T,t)$.
\end{proof}

The rank-$K$ guarantee uses block ordering. Arbitrary interleavings retain
the product-term bound $K(K+1)/2$, but not the preceding grouping argument.

\begin{theorem}[Exact homogeneous multilayer ranks]
	\label{thm:multilayer-exact}
	Suppose $P_A=A_0^{\otimes p}$ and $P_T=T_0^{\otimes q}$ have binary local
	factors with $0<|\mu_A|,|\mu_T|<1$. Assume identical, nonstationary
	personalization within each block and $0<\beta<1$.
	The exact rank at the boundary between blocks is $\min(p+1,q+1)$.
	If $p=q$, the complete profile in either block order is
	\begin{equation}
		r_k(x)=\min(k+1,2q-k+1),\qquad 1\le k<2q.
		\label{eq:multilayer-exact}
	\end{equation}
\end{theorem}

\begin{proof}
	Use the elementary symmetric tensors of
	Corollary~\ref{cor:binary-expansion} in each block. Since
	\[
	P_AE_i^A=\mu_A^iE_i^A,\qquad P_TE_j^T=\mu_T^jE_j^T,
	\qquad v=\sum_{i=0}^p\sum_{j=0}^q E_i^A\otimes E_j^T,
	\]
	the PageRank equation gives
	\begin{equation}
		x=\sum_{i=0}^p\sum_{j=0}^q c(i,j)E_i^A\otimes E_j^T,
		\qquad c(i,j)=\frac{1-\alpha}
		{1-\alpha[\beta\mu_A^i+(1-\beta)\mu_T^j]}.
		\label{eq:multilayer-expansion}
	\end{equation}
	The local bases are invertible, so the families $(E_i^A)$ and $(E_j^T)$
	are linearly independent. At the block boundary,
	\[
	r_p(x)=\rank[c(i,j)]_{\substack{0\le i\le p\\0\le j\le q}}.
	\]
	Set $a_i=1-\alpha\beta\mu_A^i$ and $b_j=\alpha(1-\beta)\mu_T^j$.
	The nodes within each family are distinct and
	\[
	c(i,j)=\frac{1-\alpha}{a_i-b_j},\qquad a_i-b_j\ge1-\alpha>0.
	\]
	The additive Cauchy determinant identity therefore gives
	$r_p(x)=\min(p+1,q+1)$.
	
	Now let $p=q$ and $1\le k\le q$. In product eigenvector coordinates,
	the coefficient unfolding is
	\[
	C_k[S',(S'',T)]=c(|S'|+|S''|,|T|),
	\]
	where $S'\subseteq\{1,\ldots,k\}$,
	$S''\subseteq\{k+1,\ldots,q\}$, and $T\subseteq\{1,\ldots,q\}$.
	Rows depend only on $|S'|$, whereas the choices
	\[
	S'_i=\{1,\ldots,i\},\quad S''=\emptyset,\quad
	T_j=\{1,\ldots,j\}\qquad(0\le i\le k,\ 0\le j\le q)
	\]
	select a full-row-rank Cauchy submatrix. Hence
	\[
	k+1=\rank[c(i,j)]_{\substack{0\le i\le k\\0\le j\le q}}
	\le\rank C_k\le k+1.
	\]
	For $q<k<2q$, put $\ell=2q-k$ and split the layer subset into
	prefix and suffix parts $T',T''$. Then
	\[
	C_k[(S,T'),T'']=c(|S|,|T'|+|T''|),\qquad |T''|\in\{0,\ldots,\ell\}.
	\]
	Taking $T'=\emptyset$ selects a Cauchy submatrix, so
	\[
	\ell+1=\rank[c(i,j)]_{\substack{0\le i\le q\\0\le j\le\ell}}
	\le\rank C_k\le\ell+1.
	\]
	Exchanging the two blocks proves the other ordering.
\end{proof}

\subsection{Stability of approximate ranks}

The standard PageRank perturbation estimate \cite{IpsenWills,LangvilleMeyer2006}
transfers structured approximations to nearby stochastic operators.

\begin{proposition}[Perturbation transfer]
	\label{prop:perturbation}
	Let $P,Q$ be column-stochastic with the same $v,\alpha$, and let $x_P,x_Q$
	denote their PageRank vectors. Then
	\begin{align}
		x_P-x_Q&=\alpha(I-\alpha P)^{-1}(P-Q)x_Q,\\
		\norm{x_P-x_Q}_1
		&\le\frac{\alpha}{1-\alpha}\norm{(P-Q)x_Q}_1
		\le\frac{\alpha}{1-\alpha}\norm{P-Q}_1.
		\label{eq:perturbation}
	\end{align}
	If $z$ has TT ranks at most $r$ and $\norm{x_Q-z}_1\le\eps_0$, the same
	$z$ approximates $x_P$ within
	$\eps_0+\alpha\norm{(P-Q)x_Q}_1/(1-\alpha)$.
\end{proposition}

\begin{proof}
	Subtracting the two PageRank equations yields
	\[
	(I-\alpha P)(x_P-x_Q)=\alpha(P-Q)x_Q,
	\qquad
	x_P-x_Q=\alpha(I-\alpha P)^{-1}(P-Q)x_Q.
	\]
	Since $\norm{x_Q}_1=1$ and
	$\norm{(I-\alpha P)^{-1}}_1\le\sum_{t\ge0}\alpha^t=(1-\alpha)^{-1}$,
	\begin{align*}
		\norm{x_P-x_Q}_1
		&\le\frac{\alpha}{1-\alpha}\norm{(P-Q)x_Q}_1
		\le\frac{\alpha}{1-\alpha}\norm{P-Q}_1,\\
		\norm{x_P-z}_1
		&\le\norm{x_P-x_Q}_1+\norm{x_Q-z}_1
		\le\frac{\alpha}{1-\alpha}\norm{(P-Q)x_Q}_1+\eps_0.
	\end{align*}
\end{proof}
\section{TT and QTT solvers for the PageRank system}
\label{sec:solvers}

\subsection{Linear-system formulation}
The following result gives a uniform $1$-norm conditioning bound \cite{LangvilleMeyer2006}.
\begin{lemma}
	\label{lem:conditioning}
	Let $\widetilde P$ be nonnegative and column-stochastic and
	$\alpha\in(0,1)$. Then
	\begin{align}
		\norm{I-\alpha\widetilde P}_1&\le1+\alpha,\\
		\norm{(I-\alpha\widetilde P)^{-1}}_1&\le\frac{1}{1-\alpha},\\
		\kappa_1(I-\alpha\widetilde P)&\le\frac{1+\alpha}{1-\alpha}.
		\label{eq:conditioning-bound}
	\end{align}
\end{lemma}

For $\alpha=0.85$, the bound is $12.33$, independently of $N$.
It concerns the global system; the local projected systems of the
alternating methods below may be conditioned differently.

Then, we have a residual-to-probability error bound.
\begin{proposition}
	\label{prop:residual-l1}
	Let $\widetilde P$ be nonnegative and column-stochastic, $0<\alpha<1$, and $v$ a
	probability vector. For any approximation $\widehat x$, put
	$e=(I-\alpha\widetilde P)\widehat x-(1-\alpha)v$ and
	$\rho_2=\norm{e}_2/\norm{(1-\alpha)v}_2$. Then
	\begin{equation}
		\norm{\widehat x-x}_1
		\le\frac{\norm{e}_1}{1-\alpha}
		\le\sqrt{N}\norm{v}_2\,\rho_2.
		\label{eq:residual-l1}
	\end{equation}
	In particular, $v=\one/N$ implies $\norm{\widehat x-x}_1\le\rho_2$,
	independently of $N$. Neither normalization nor nonnegativity of
	$\widehat x$ is required.
\end{proposition}

\begin{proof}
	By Lemma~\ref{lem:conditioning},
	\begin{align*}
		\widehat x-x&=(I-\alpha\widetilde P)^{-1}e,\\
		\norm{\widehat x-x}_1
		&\le\frac{\norm{e}_1}{1-\alpha}
		\le\frac{\sqrt N\norm{e}_2}{1-\alpha}
		=\frac{\sqrt N\norm{(1-\alpha)v}_2}{1-\alpha}\rho_2
		=\sqrt N\norm{v}_2\rho_2.
	\end{align*}
	For $v=\one/N$, $\sqrt N\norm{v}_2=1$.
\end{proof}

Proposition~\ref{prop:residual-l1} involves the exact residual; in practice
$e$ is evaluated in floating-point arithmetic, so the bound holds up to
rounding errors in this evaluation. For general personalization, the factor
$\sqrt{N}\norm{v}_2$ cannot be removed. The bound also certifies part of the
ranking: if $\norm{\widehat x-x}_1\le E$ and $|\widehat x_i-\widehat x_j|>E$,
then $x_i$ and $x_j$ are ordered as $\widehat x_i$ and $\widehat x_j$, since
$|(\widehat x_i-x_i)-(\widehat x_j-x_j)|\le E$. Recovering the full ranking,
however, still requires access to all $N$ entries.

Algorithm~\ref{alg:qtt-power} mirrors \eqref{eq:power} and rounds after each
affine update.

\begin{algorithm}[t]
	\caption{Rounded TT/QTT PageRank power iteration}
	\label{alg:qtt-power}
	\begin{algorithmic}[1]
		\Require TT/QTT representations of $\widetilde P$, $v$, and a probability vector $x_0$;
		rounding tolerance $\eps_{\mathrm{round}}$;
		residual tolerance $\tau$; update limit $\ell_{\max}$.
		\For{$\ell=0,\ldots,\ell_{\max}$}
		\State $e_\ell\gets(I-\alpha\widetilde P)x_\ell-(1-\alpha)v$
		\If{$\norm{e_\ell}_2/\norm{(1-\alpha)v}_2\le\tau$}
		\State \Return $(x_\ell,\mathrm{converged})$
		\EndIf
		\If{$\ell<\ell_{\max}$}
		\State $y\gets\alpha\widetilde P x_\ell+(1-\alpha)v$
		\State $y\gets\mathrm{round}(y,\eps_{\mathrm{round}})$
		\State $\sigma\gets\one^Ty$
		\State $x_{\ell+1}\gets y/\sigma$
		\EndIf
		\EndFor
		\State \Return $(x_{\ell_{\max}},\mathrm{not\ converged})$
	\end{algorithmic}
\end{algorithm}

The rounding step uses TT-SVD truncation \cite{Oseledets2011}, and the sum
$\one^Ty$ is a contraction with the rank-one vector $\one$. In contrast with
the construction \eqref{eq:stationary-tail}, TT rounding does not preserve
entrywise nonnegativity in general; we check it explicitly when full vectors
are available. The stopping test uses the residual of the current iterate,
which, by Proposition~\ref{prop:residual-l1}, bounds its $\ell_1$ error.
Since TT-SVD truncation controls the relative error in the Euclidean norm,
$\eps_{\mathrm{round}}$ does not by itself bound the $\ell_1$ error; the
residual test does.

\subsection{MALS-type alternating solver}

Let
\begin{equation}
	B=I-\alpha\widetilde P,
	\qquad f=(1-\alpha)v.
\end{equation}
The MALS-type adaptation \cite{HoltzRohwedderSchneider2012} alternates over cores.
For a core frame $X_{\ne k}$, with $x=X_{\ne k}c_k$, the local equation is
\begin{equation}
	(X_{\ne k}^TBX_{\ne k})c_k=X_{\ne k}^Tf.
	\label{eq:projected-solve}
\end{equation}
Orthogonalization keeps the frame columns orthonormal, and local GMRES
acts on the projected nonsymmetric operator.
\begin{proposition}
	For orthonormal $X_{\ne k}$ and any $c$,
	$c^TX_{\ne k}^TBX_{\ne k}c\ge(1-\alpha\norm{\widetilde P}_2)\norm{c}_2^2$,
	so the local matrix in \eqref{eq:projected-solve} is nonsingular when
	$\alpha\norm{\widetilde P}_2<1$, in particular when $\widetilde P$ is doubly
	stochastic.
\end{proposition}

\begin{proof}
	Set $X=X_{\ne k}$, $H=X^TBX$, and $z=Xc$. Since $X^TX=I$,
	\[
	\norm{z}_2^2=c^TX^TXc=\norm{c}_2^2,
	\]
	\begin{align*}
		c^THc
		&=\norm{z}_2^2-\alpha z^T\widetilde Pz\\
		&\ge\norm{z}_2^2-\alpha\norm{z}_2\norm{\widetilde Pz}_2\\
		&\ge(1-\alpha\norm{\widetilde P}_2)\norm{c}_2^2.
	\end{align*}
	Thus, if $\alpha\norm{\widetilde P}_2<1$,
	\[
	Hc=0\quad\Longrightarrow\quad
	0\ge(1-\alpha\norm{\widetilde P}_2)\norm{c}_2^2
	\quad\Longrightarrow\quad c=0.
	\]
	For doubly stochastic $\widetilde P$,
	\[
	\norm{\widetilde P}_2
	\le\sqrt{\norm{\widetilde P}_1\norm{\widetilde P}_\infty}=1,
	\qquad \alpha\norm{\widetilde P}_2\le\alpha<1.
	\]
\end{proof}
For a general column-stochastic $\widetilde P$, only
$\norm{\widetilde P}_2\le\norm{\widetilde P}_\infty^{1/2}$ holds, and
nonsingularity of the local matrix is not guaranteed.

Furthermore, either a one-site alternating method or two-site MALS can be
used. The two-site method performs essentially the same operations as the
one-site method, but updates two neighboring cores simultaneously and
then separates them using a truncated SVD to adapt the rank.
Specifically, MALS \cite{HoltzRohwedderSchneider2012}
merges two neighboring cores, solves \eqref{eq:projected-solve} in the
enlarged frame, and splits the result using a truncated SVD. This adapts
the ranks without a separate enrichment vector. Both alternating methods
solve the original nonsymmetric system without forming normal equations
or minimizing an eigenvalue objective. However, the one-site method
cannot increase the ranks and may therefore fail to achieve the desired
accuracy if the initial ranks are insufficient.

Alternatively, an AMEn-type solver \cite{DolgovSavostyanov2014} can be
used to adapt the ranks through enrichment with residual-based directions,
thereby expanding the bond spaces.
In a left-to-right sweep, the enrichment uses the global
residual projected only onto the left interface of the current solution,
as in \cite{DolgovSavostyanov2014}. The fully projected local residual
cannot be used instead, since it is close to zero after an accurate local
solve, by the Galerkin condition. We evaluate the global residual exactly
in TT format using direct sums of cores. When a bond grows, the neighboring
core is padded with zeros so that the represented vector remains unchanged
until the next local update.

The convergence theory for AMEn and MALS in
\cite{DolgovSavostyanov2014,HoltzRohwedderSchneider2012} assumes a symmetric
positive definite matrix and therefore does not cover the nonsymmetric
matrix $B$. We accept a solution only when its global residual satisfies
the prescribed tolerance.

\subsection{Computational cost}

Let $d$ be the number of TT modes, $n$ a uniform mode size,
$R$ a representative TT-matrix rank of $\widetilde P$, and $r$ a
representative TT rank of the vector iterates. Table~\ref{tab:complexity} lists
standard storage and contraction estimates. Constants and the precise
AMEn/DMRG sweep cost depend on orthogonalization, local solvers, and truncation
strategy.

\begin{table}[t]
	\centering
	\caption{Indicative TT costs \cite{Oseledets2011}. The cost of an alternating sweep
		depends on the implementation.}
	\label{tab:complexity}
	\begin{tabular}{p{0.28\linewidth}p{0.44\linewidth}p{0.18\linewidth}}
		\toprule
		Operation & Indicative cost & Rank\\
		\midrule
		Store TT matrix & $\bigO(dn^2R^2)$ & $R$\\
		Store TT vector & $\bigO(dnr^2)$ & $r$\\
		TT matrix--vector product & $\bigO(dn^2R^2r^2)$ & $Rr$\\
		Round raw product & $\bigO(dn(Rr)^3)$ & adaptive\\
		Inner product $\one^Tx$ & $\bigO(dnr^2)$ & scalar\\
		Alternating sweep & polynomial in $d,n,R,r$; typically cubic in $r$ & adaptive\\
		\bottomrule
	\end{tabular}
\end{table}

Thus a small operator rank is not sufficient: the ranks of the iterates and
of the intermediate quantities determine the cost. In Table~\ref{tab:complexity},
$R$ and $r$ bound the ranks of the operands at each operation, which may
exceed the rank of the final solution. Direct sums, enrichment, and two-site
merging can increase temporary dimensions. Local Krylov iterations and the
number of sweeps are additional factors; the rank bounds of
Section~\ref{sec:solution-ranks} do not
bound these algorithmic quantities.
\section{Symmetry reduction for homogeneous models}
\label{sec:symmetry}

Homogeneous product chains can be aggregated by coordinate counts
\cite{ZhouLange2009}; this is an instance of lumpability \cite{KemenySnell1960}. We state this reduction explicitly,
since it provides the symmetry-reduced reference solvers used for the
homogeneous models in Section~\ref{sec:experiments}.

\begin{proposition}[Binary count-chain reduction]
	\label{prop:symmetry}
	Let $P=P_0^{\otimes d}$ and $v=v_0^{\otimes d}$, where
	$P_0=\left[\begin{smallmatrix}a&b\\1-a&1-b\end{smallmatrix}\right]$
	is column-stochastic. Let $|i|$ denote the Hamming weight of a binary state.
	Define the $(d+1)\times(d+1)$ matrix
	\begin{equation}
		H_{k,j}=\sum_{h=\max(0,k-d+j)}^{\min(j,k)}
		\binom{j}{h}(1-b)^h b^{j-h}
		\binom{d-j}{k-h}(1-a)^{k-h}a^{d-j-k+h},
		\label{eq:count-chain}
	\end{equation}
	and let $\bar v_j=\sum_{|i|=j}v_i$. If
	$(I-\alpha H)z=(1-\alpha)\bar v$, then the full PageRank vector is
	\begin{equation}
		x_i=\frac{z_{|i|}}{\binom{d}{|i|}}.
		\label{eq:count-lift}
	\end{equation}
	For two homogeneous blocks of $p$ and $q$ modes, with $v$ the Kronecker product
	of the two block vectors, the corresponding reduced
	transition is $\beta H_A\otimes I+(1-\beta)I\otimes H_T$,
	on $(p+1)(q+1)$ states.
\end{proposition}

\begin{proof}
	For a source state $i$ with $|i|=j$, the next Hamming weight $J'$ satisfies
	\[
	J'\mid(|i|=j)\ \overset{d}{=}\ U_j+V_j,
	\qquad U_j\sim\operatorname{Bin}(j,1-b),\quad
	V_j\sim\operatorname{Bin}(d-j,1-a),\quad U_j\perp V_j.
	\]
	Thus
	\[
	H_{k,j}=\Pr(U_j+V_j=k),\qquad H\ge0,\qquad\one^TH=\one^T,
	\]
	and the binomial convolution gives \eqref{eq:count-chain}.
	Define aggregation and lifting by
	\[
	S_{j,i}=\mathbf1_{\{|i|=j\}},\qquad
	L_{i,j}=\frac{\mathbf1_{\{|i|=j\}}}{\binom dj},\qquad
	SL=I,\qquad SP=HS.
	\]
	For every coordinate-permutation matrix $\Pi$,
	\[
	\Pi P=P\Pi,\quad \Pi v=v
	\quad\Longrightarrow\quad
	(I-\alpha P)\Pi x=(1-\alpha)v
	\quad\Longrightarrow\quad\Pi x=x.
	\]
	Hence $x=LSx$. With $z=Sx$,
	\[
	(I-\alpha H)z=S(I-\alpha P)x=(1-\alpha)Sv=(1-\alpha)\bar v,
	\qquad x_i=(Lz)_i=\frac{z_{|i|}}{\binom d{|i|}}.
	\]
	For two blocks, $S=S_A\otimes S_T$ and
	\[
	SP_{\mathrm{multi}}
	=\bigl[\beta H_A\otimes I+(1-\beta)I\otimes H_T\bigr]S.
	\]
	Independent within-block permutations give the lift $L=L_A\otimes L_T$.
\end{proof}

\begin{corollary}[Residual norms after lifting]
	For an approximation $\widehat z$ of $z$, let
	$e=(I-\alpha H)\widehat z-(1-\alpha)\bar v\in\R^{d+1}$, with entries $e_j$. The
	residual $e_{\mathrm{full}}$ of the vector $\widehat x$ obtained from $\widehat z$ by
	\eqref{eq:count-lift} in the full system satisfies
	\[
	\norm{e_{\mathrm{full}}}_1=\sum_j|e_j|,\qquad
	\norm{e_{\mathrm{full}}}_2^2=\sum_j\frac{e_j^2}{\binom dj}.
	\]
	For two blocks the denominator becomes $\binom pi\binom qj$, with a sum
	over both counts.
\end{corollary}

\begin{proof}
	Let $L$ and $S$ be the lifting and aggregation maps above.
	Permutation invariance gives $P\operatorname{range}(L)\subseteq
	\operatorname{range}(L)$, and therefore
	\[
	PL=LSP L=LH,\qquad v=L\bar v,
	\]
	\[
	e_{\mathrm{full}}=(I-\alpha P)L\widehat z-(1-\alpha)v
	=L\bigl[(I-\alpha H)\widehat z-(1-\alpha)\bar v\bigr]=Le.
	\]
	Consequently,
	\begin{align*}
		\norm{e_{\mathrm{full}}}_1
		&=\sum_{j=0}^d\binom dj\frac{|e_j|}{\binom dj}
		=\sum_{j=0}^d|e_j|,\\
		\norm{e_{\mathrm{full}}}_2^2
		&=\sum_{j=0}^d\binom dj\left(\frac{e_j}{\binom dj}\right)^2
		=\sum_{j=0}^d\frac{e_j^2}{\binom dj}.
	\end{align*}
	For two blocks, the class size is $\binom pi\binom qj$.
\end{proof}

Since the $\ell_1$ norm is preserved, Proposition~\ref{prop:residual-l1}
applied to the full system gives
$\norm{\widehat x-x}_1\le\norm{e}_1/(1-\alpha)$, where $e$
is computed only in dimension $d+1$.
\section{Numerical experiments}
\label{sec:experiments}

We compare rounded QTT power iteration and two-site MALS on product and
multilayer models. Sparse, product-action, and symmetry-reduced solvers
provide reference comparisons. All configured cases of these methods are
reported, including unmet accuracy targets and unrun baselines.

\paragraph{Solver settings.}
Throughout the experiments, MALS denotes the \emph{two-site} algorithm:
two neighboring cores are optimized together and split by a truncated SVD.
It starts from the rank-one personalization vector and adapts its ranks;
no fixed solution rank is prescribed. Unless stated otherwise, rounding
uses relative tolerance $10^{-12}$ without a truncation rank cap.

MALS allows 20 bidirectional sweeps. Local GMRES uses tolerance $10^{-12}$,
restart 40, and at most 100 iterations. A rank above 512 or local dimension
above 2500 invalidates a solve. Power iteration and global GMRES allow
1200 iterations; global GMRES uses restart 40 and no preconditioner.
All iterative methods start from the personalization vector.

\paragraph{Accuracy checks.}
The homogeneous grids use $\alpha=0.85$, uniform personalization, and
$\tau=10^{-10}$ for
\begin{equation}
	\mathrm{res}(x)=
	\frac{\norm{(I-\alpha P)x-(1-\alpha)v}_2}{\norm{(1-\alpha)v}_2}.
	\label{eq:relative-residual}
\end{equation}
By Proposition~\ref{prop:residual-l1}, acceptance requires
\[
\mathrm{res}(x)\le\tau\quad\text{for uniform }v,
\qquad
\sqrt N\norm{v}_2\,\mathrm{res}(x)\le\tau
\quad\text{for heterogeneous }v.
\]
Residuals are recomputed after rounding and rescaling. For uniform $v$,
the equivalent system is evaluated with
\[
y=2^{d/2}x,\qquad
(I-\alpha P)y=(1-\alpha)(1/\sqrt2,1/\sqrt2)^{\otimes d}.
\]
QR contractions avoid cancellation in the residual norm. At the largest
sizes, 128-bit recomputation on the returned Float64 cores checks the
evaluation precision; it is not an interval-arithmetic certificate.

Each accepted repetition must also pass the convergence checks and have
mass error at most $10^{-9}$. For $d\le16$, product-action GMRES at
tolerance $10^{-13}$ supplies a reference for the $\ell_1$ and $\ell_2$
errors. Nonnegativity is checked when full vectors are available.

Small tests cover tensorization, MPO actions, dangling nodes, sparse
personalization, and dense/sparse consistency. Another 145 exact-rational
checks cover the rank formulas, approximation bounds, and symmetry reduction.
These checks are excluded from timings.

\paragraph{Timing and storage.}
Times are medians and interquartile ranges of five runs after one warmup.
They include the final Float64 residual and mass checks, but exclude
compilation, assembly, reference construction, and high-precision checks.
Single-run diagnostic histories are not timing benchmarks.

Measurements use Julia 1.12.2 on an Intel Core i5-8259U at 2.30 GHz with
8 GiB RAM, one Julia thread, and one OpenBLAS thread (0.3.29).
Inputs, settings, raw samples, source hashes, and figure scripts are
available from the authors upon request.

A Float64 TT vector with $s$ core entries occupies $8s$ bytes, compared
with $8N$ bytes for an explicit vector. These counts exclude workspaces
and object overhead. Explicit storage at unrun sizes is theoretical;
classical solve times are not extrapolated.


\subsection{Experiment 1: product transitions}
\label{sec:experiment-one}

\paragraph{Model and objective.}
We use the deterministic adjacency and its column-normalized transition
\[
A=A_1^{\otimes d},\qquad
A_1=\begin{pmatrix}1&1\\1&0\end{pmatrix},\qquad
P_1=\begin{pmatrix}1/2&1\\1/2&0\end{pmatrix},\qquad P=P_1^{\otimes d}.
\]

The adjacency has $3^d$ nonzeros and no dangling vertices. The MPO ranks
of $P$ and $I-\alpha P$ are at most one and two. We use
$d\in\{8,10,12,14,20,32,40,50,55,64\}$.

QTT power and two-site MALS are compared with sparse power/GMRES and
explicit-vector product-action power/GMRES through $d=14$.
Larger classical cases are marked unrun.

\begin{figure}[htbp]
	\centering
	\includegraphics[width=\linewidth]{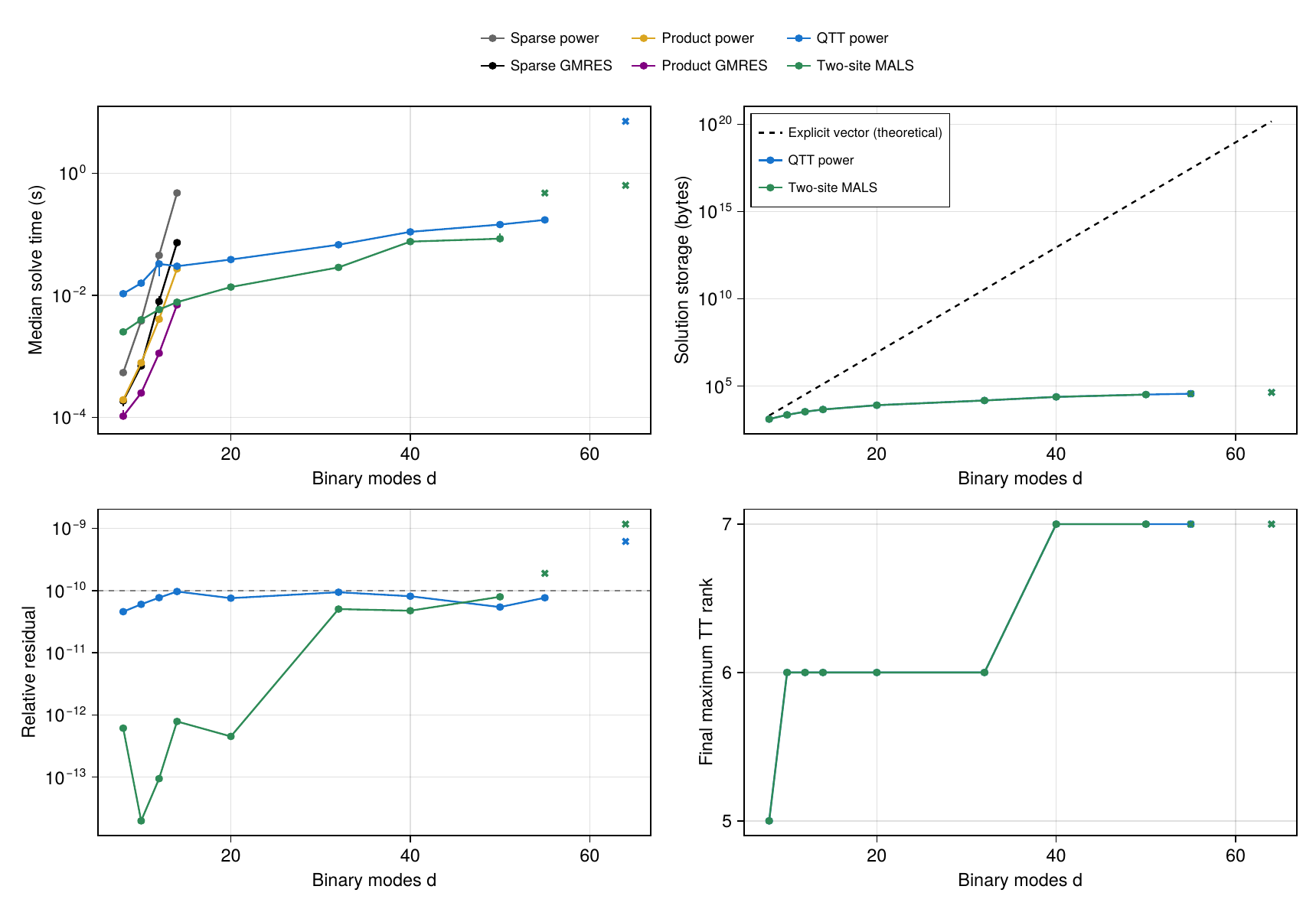}
	\caption{Experiment 1. Top: warmed solve times with interquartile ranges and
		solution storage in bytes. Bottom: recomputed relative residuals and final
		maximum TT ranks. Classical curves stop at executed sizes. Failed numerical
		runs are marked by crosses and are excluded from successful-performance
		curves. Coincident storage and rank curves indicate identical values.
		The dashed storage curve is theoretical.}
	\label{fig:experiment-one}
\end{figure}

\paragraph{Results.}
In Figure~\ref{fig:experiment-one}, two-site MALS is faster than QTT power
where both methods meet the accuracy target. Over the shared small-size
range, the classical timings grow more steeply, although product-action
GMRES remains competitive with MALS.

The TT storage curves grow slowly compared with the theoretical storage
of an explicit vector. The two tensor methods have nearly coincident
rank and storage curves, with only small increases in rank as $d$ grows.

The residual panel shows the limits of the default settings. At $d=55$,
QTT power remains below the target while MALS exceeds it; at $d=64$,
both exceed it. The small ranks at these sizes therefore do not by
themselves establish the required accuracy.

\begin{figure}[htbp]
	\centering
	\includegraphics[width=\linewidth]{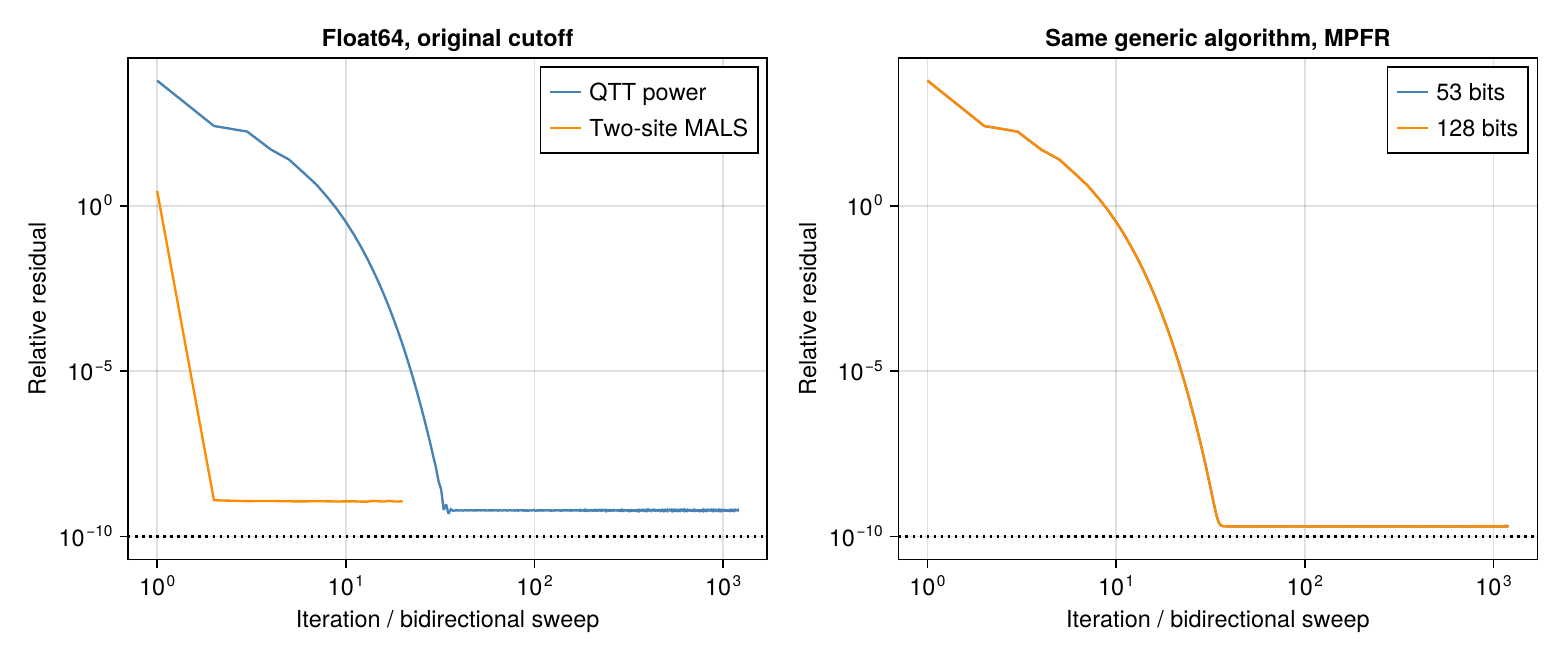}
	\caption{Single-run residual histories at $d=64$. Left: QTT power and
		two-site MALS with default settings; steps denote power iterations or
		bidirectional MALS sweeps. Right: the same generic power algorithm at
		53 and 128 bits. The dotted line marks $10^{-10}$.}
	\label{fig:diagnostics}
\end{figure}

\paragraph{Sensitivity at $d=64$.}
\label{sec:diagnostics}
Figure~\ref{fig:diagnostics} shows an initial residual decrease followed
by stagnation above the target for both default solvers. MALS reaches
its plateau in fewer sweeps than the number of iterations needed by QTT
power; these step counts do not represent equal computational work.

The right panel compares the same generic QR/SVD power implementation
in MPFR arithmetic \cite{FousseEtAl2007}, with cutoff $10^{-12}$ and
1200 iterations. The 53-bit and 128-bit curves overlap, including their
plateau above the target. Higher precision alone does not remove this
stagnation under the tested settings.

\paragraph{Heterogeneous factors.}
To remove the homogeneous permutation symmetry, let
\[
t_j=\frac{2j-d-1}{d+1},\qquad
u_j=\frac{2((7j)\bmod(d+1))}{d+1}-1,
\]
and, for $h\in\{0,1/2,1\}$, set
\begin{align*}
	\mu_j&=\tfrac12+\tfrac{h}{10}t_j,&
	\pi_j&=(0.7+0.08hu_j,\;0.3-0.08hu_j)^T,\\
	v_j&=(0.5+0.04ht_j,\;0.5-0.04ht_j)^T,&
	P_j&=\mu_j I_2+(1-\mu_j)\pi_j\one^T.
\end{align*}

All factors are strictly positive and $v_j\ne\pi_j$.
For $h>0$, distinct local eigenvalues prevent the identical-factor
Hamming reduction. We use $d\in\{8,12,16,24,32\}$,
$\tau\in\{10^{-6},10^{-10}\}$, and rounding tolerance $\tau/100$.

All 60 QTT-power and MALS configurations pass the 128-bit checks, using
\[
\prod_j(\sqrt2\norm{v_j}_2)\,\mathrm{res}(x)\le\tau.
\]
Product-action GMRES supplies explicit references through $d=16$;
larger errors are bounded by the residual.

\begin{figure}[htbp]
	\centering
	\includegraphics[width=\linewidth]{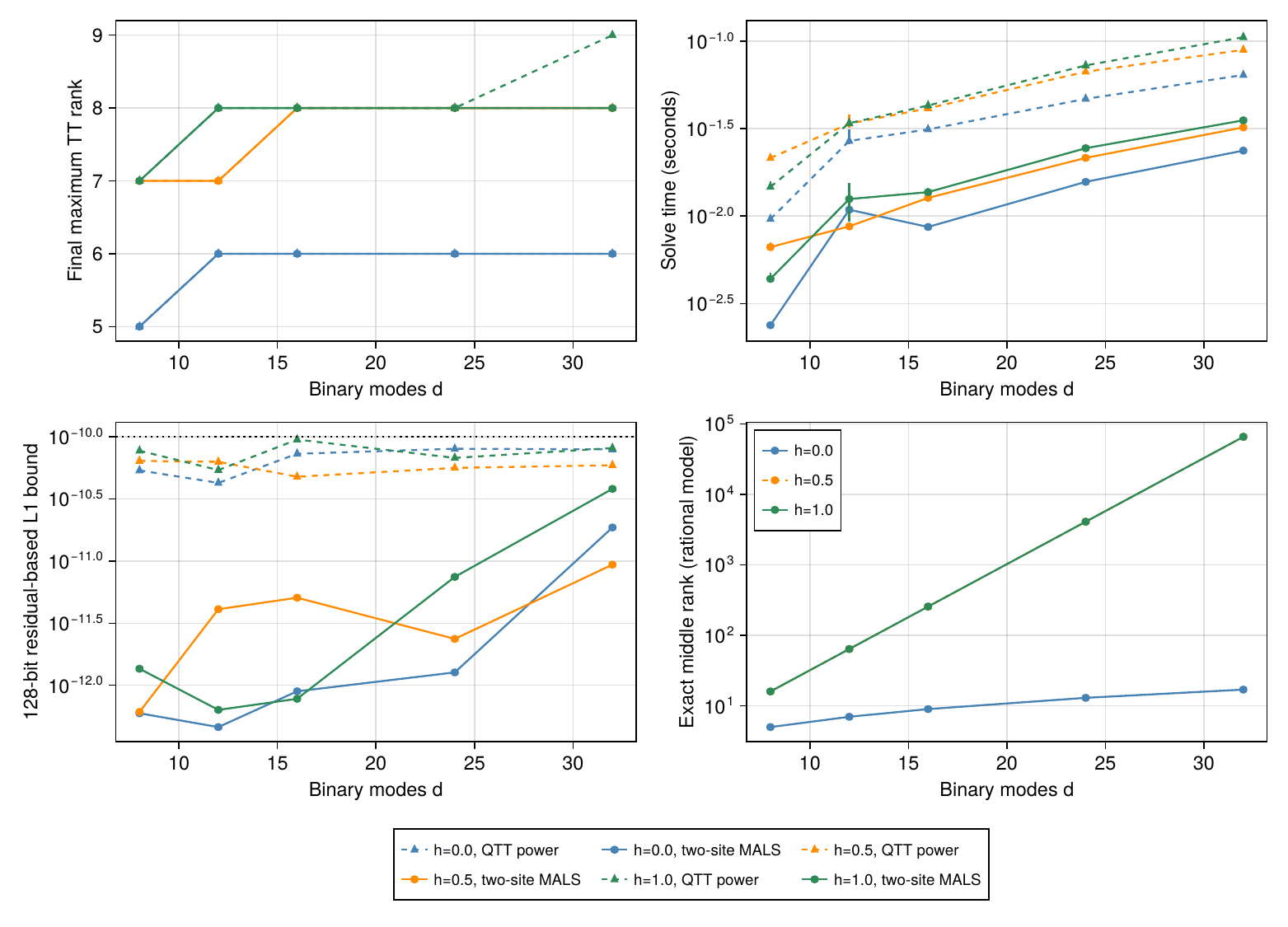}
	\caption{Heterogeneous sub-study of Experiment 1, $\tau=10^{-10}$.
		Top: measured final ranks and solve times with interquartile ranges.
		Bottom left: residual-based
		$\ell_1$ bounds recomputed at 128 bits; the dotted line is the target.
		Bottom right: exact middle ranks of the rational model, obtained from
		spectral-product counts, not numerical SVD. The two heterogeneous exact-rank
		curves coincide at the plotted sizes. All displayed solves are accepted.}
	\label{fig:heterogeneous}
\end{figure}

Figure~\ref{fig:heterogeneous} shows that the computed ranks remain small
and mostly level off as the number of modes increases. Heterogeneous
factors require somewhat larger ranks than homogeneous factors. MALS
is faster than QTT power throughout the displayed comparisons, and both
methods keep their error bounds below the target.

The exact-rank panel shows a different trend: the heterogeneous exact
ranks grow rapidly, while the numerical approximation ranks remain small.
The exact ranks come from spectral-product enumeration of the rational
model using Theorem~\ref{thm:spectral-product}; the solvers use rounded
Float64 factors.

\paragraph{Positive constructions and damping.}

We compare normalized Neumann, stationary-tail, and two-site MALS
approximations at $\ell_1$ target $10^{-8}$, using
\begin{gather*}
	d\in\{8,12\},\quad \mu\in\{0.3,0.7\},\quad
	\alpha\in\{0.5,0.85,0.95,0.99\},\\
	\pi_0=(0.7,0.3)^T,\qquad v_0=(0.5,0.5)^T.
\end{gather*}
Neumann chooses $K$ from $2\alpha^K\le10^{-8}$; the stationary tail uses
\eqref{eq:mixing-bound}. Both produce nonnegative CP representations.
For $d=12$, $\mu=0.7$, the damping-uniform bound permits $K=57$;
Table~\ref{tab:revision-constructions} gives the smaller damping-dependent choices.

\begin{table}[htbp]\centering\small
	\caption{Constructive approximations at $d=12$, $\mu=0.7$, target $\ell_1$ error $10^{-8}$. $K_N$ and $K_T$ count retained time terms (the tail adds one stationary term); errors are measured against product-action GMRES. The damping-uniform tail bound permits $K=57$ in every row.}\label{tab:revision-constructions}
	\begin{tabular}{rrrrrr}\toprule $\alpha$ & $K_N$ & $K_T$ & Neumann error & Tail error & \shortstack{Two-site MALS\\error}\\\midrule
		0.50 & 28 & 19 & $3.11\times10^{-9}$ & $2.06\times10^{-9}$ & $2.55\times10^{-11}$ \\
		0.85 & 118 & 37 & $1.91\times10^{-9}$ & $2.07\times10^{-9}$ & $7.15\times10^{-14}$ \\
		0.95 & 373 & 45 & $8.07\times10^{-10}$ & $1.96\times10^{-9}$ & $5.05\times10^{-14}$ \\
		0.99 & 1902 & 46 & $1.79\times10^{-10}$ & $1.89\times10^{-9}$ & $4.63\times10^{-11}$ \\
		\bottomrule\end{tabular}\end{table}

At $d=12$, $\mu=0.7$, and $\alpha=0.99$, Neumann needs 1902 terms,
whereas the stationary tail needs 47 including its stationary term.
Both compress to TT rank six; MALS directly returns rank five.
Term counts bound the TT rank but need not equal it.

CP construction takes $3.99$ ms and $0.101$ ms, respectively.
Expansion adds $104$ ms and $1.50$ ms; dense-to-TT conversion adds about
$0.7$ ms. MALS takes $7.10$ ms. These timings produce different output
formats; dense expansion is used only for this small diagnostic.
TT compression does not guarantee nonnegativity.

The exact positive decomposition of Theorem~\ref{thm:positive-decomposition}
also has numerical limitations. For $\mu=0.5$, $\alpha=0.85$, and
$d\in\{4,8,12,20\}$, we test 53, 128, and 256 bits.
At 128 bits, the largest moment defect is $3.09\times10^{-38}$,
with positive weights and nodes in the support hull.

However, moment-matrix Cholesky fails at $d=20$ in 53-bit arithmetic.
At $d=12$, the smallest weight changes from $0.0890627$ to $0.0890807$
between 53 and 128 bits. Small moment defects alone do not ensure accurate
quadrature parameters \cite{Gautschi2004}; this construction is not used
as a general solver.

\FloatBarrier

\subsection{Experiment 2: nonstationary multilayer dynamics}
\label{sec:experiment-two}

\paragraph{Model and objective.}
Let the spatial and layer state spaces both have size $2^q$, that is,
$p=q$ in Theorem~\ref{thm:multilayer-exact}, and set
\[
P_A=A_0^{\otimes q},\quad
P_T=T_0^{\otimes q},\qquad
A_0=\begin{pmatrix}0.9&0.3\\0.1&0.7\end{pmatrix},\quad
T_0=\begin{pmatrix}0.65&0.2\\0.35&0.8\end{pmatrix}.
\]
With layer bits varying fastest, the joint transition is
\begin{equation}
	P_{\mathrm{multi}}=
	\beta P_A\otimes I_{2^q}+
	(1-\beta)I_{2^q}\otimes P_T,\qquad N=2^{2q}.
	\label{eq:revised-multilayer}
\end{equation}

The MPO ranks of $P_{\mathrm{multi}}$ and $I-\alpha P_{\mathrm{multi}}$
are at most two and three. Uniform personalization is nonstationary in
both blocks. The grid $q\in\{4,6,8,10,14\}$,
$\beta\in\{0.2,0.5,0.8\}$ gives 15 model configurations.

\begin{figure}[htbp]
	\centering
	\includegraphics[width=\linewidth]{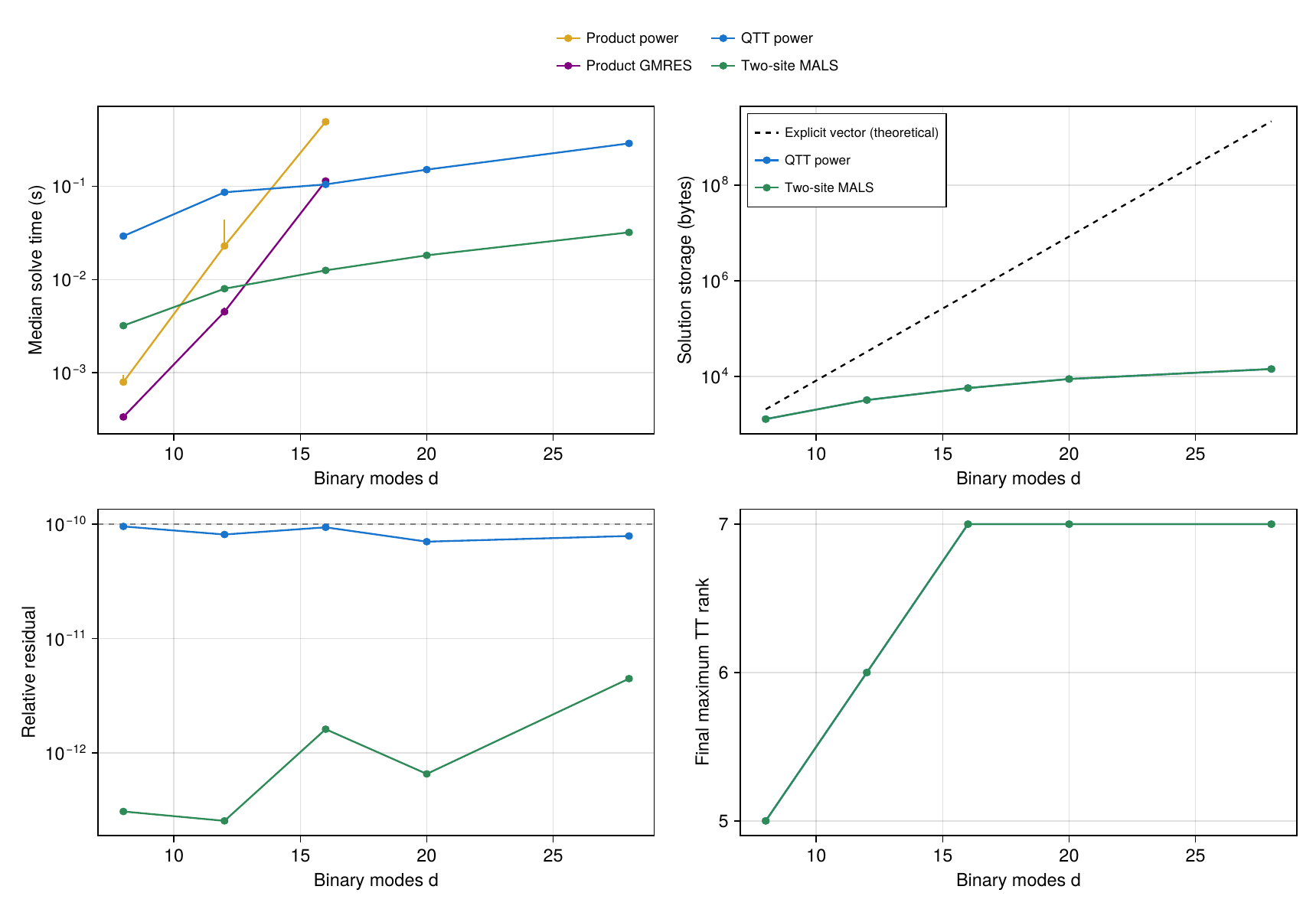}
	\caption{Experiment 2 at $\beta=0.5$. Both spatial and layer dimensions grow,
		with total binary mode count $d=2q$. Panels use the same definitions as
		Figure~\ref{fig:experiment-one}. Explicit-vector comparisons are measured only
		through $d=16$; storage beyond that point is a theoretical count.}
	\label{fig:experiment-two}
\end{figure}

QTT power and two-site MALS are compared with product-action power and
GMRES through $2q=16$. Tensor runs continue to $N=2^{28}$.
Figure~\ref{fig:experiment-two} shows $\beta=0.5$. All tested coupling
weights pass the acceptance checks, including the high-precision residual
checks at the largest size.

\paragraph{Results.}
In Figure~\ref{fig:experiment-two}, two-site MALS is faster than QTT
power across the plotted sizes. The product-action baselines are faster
at the smallest size, but their timings increase more steeply and exceed
the MALS timings at the largest shared size.

Both tensor methods remain below the residual target, with smaller
residuals for MALS. Their rank curves coincide and level off at the
larger sizes. Their storage curves also coincide and grow much more
slowly than the theoretical storage of an explicit vector.

\paragraph{Symmetry-aware comparisons for both families.}
The homogeneous class systems of Section~\ref{sec:symmetry} pass the
accuracy target, including high-precision checks against the rational
models. Class transitions use Bernoulli convolutions and exact integer
class sizes; residuals use the physical weights of that section.

\begin{figure}[htbp]
	\centering
	\includegraphics[width=\linewidth]{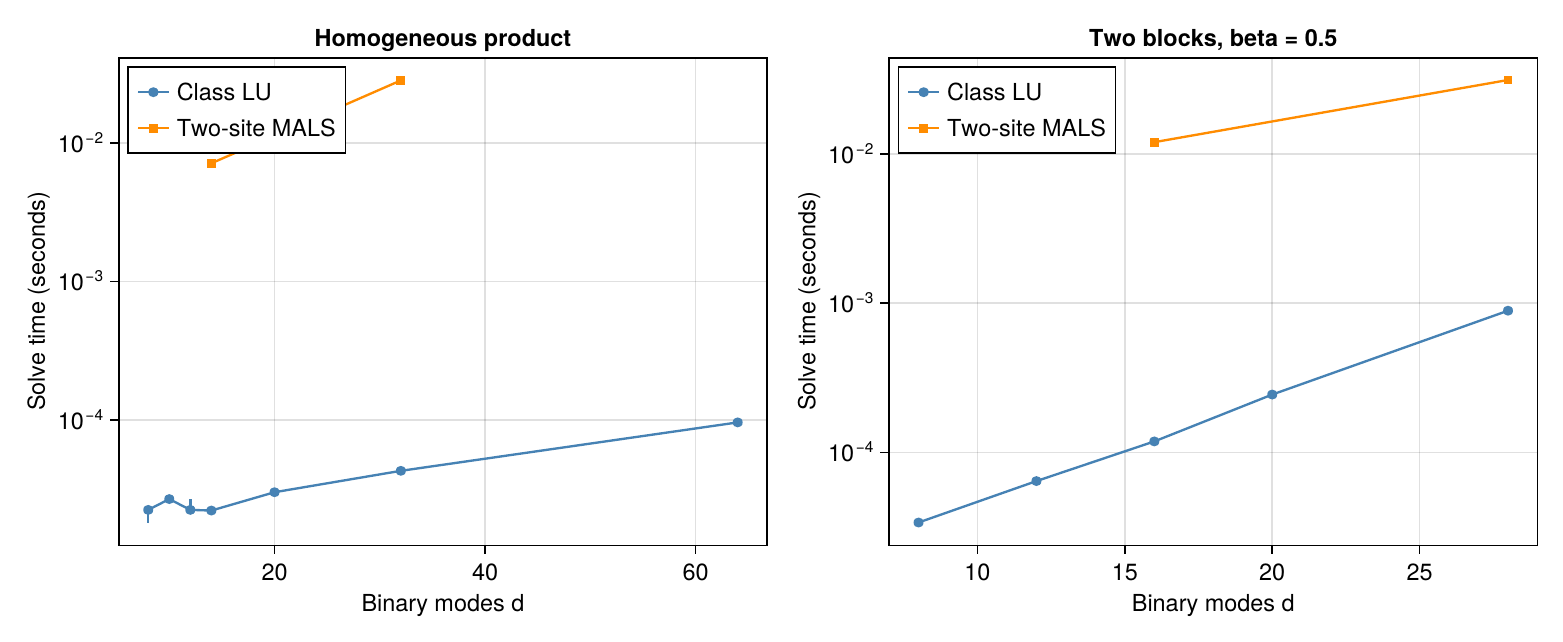}
	\caption{Symmetry-aware timings with interquartile ranges. Class LU
		returns class masses at all original sizes; two-site MALS is re-timed at four
		paired configurations and returns TT cores. Only executed sizes are shown;
		line segments connect measurements and are not extrapolations.}
	\label{fig:symmetry-timings}
\end{figure}

In both panels of Figure~\ref{fig:symmetry-timings}, class LU is
substantially faster than two-site MALS at every paired size.
This comparison concerns homogeneous models with a count-chain reduction.
LU returns class masses and MALS returns TT cores; the timings exclude
assembly and output conversion.

\subsection{Real-data example: NYC mobility}
\label{sec:nyc-real}

We apply \eqref{eq:multilayer-P} to the NYC rideshare mobility tensor of
\cite{ChenNYCMobility2024}. It is built from the $40{,}437{,}576$ High Volume
For-Hire Vehicle trip records of the NYC Taxi and Limousine Commission for
April and May 2024, aggregated by pickup zone, drop-off zone and hour. The
tensor has size $265\times265\times1464$ and $14{,}167{,}215$ nonzero entries;
$262$ taxi zones appear in the records.

The spatial layer is the directed weighted graph of the $262$ zones, in which
the edge from zone $j$ to zone $i$ is weighted by the number of trips from $j$
to $i$ over the two months. It has $62{,}087$ edges, including $260$ self-loops,
so $90\%$ of the origin--destination pairs are observed. $P_A$ is this count
matrix normalized by columns. The temporal layer is a prescribed cycle over the
$1464$ hourly steps, and $v$ is the number of pickups in each zone and hour,
normalized to sum one.
We take $\alpha=0.85$ and $\beta=0.5$. Padding the zones to $2^9$ and the hours to
$2^{11}$ with isolated states of zero personalization gives $N=2^{20}$; the
padded states have zero PageRank, and the solution on the original states is
unchanged.
Since the QTT ranks of the reference solution are known, we use one-site
ALS with these ranks.

\begin{table}[H]
	\centering\small
	\caption{NYC residuals and reference errors in Float64: maxima over five
		classical runs and one hybrid ALS run.}
	\label{tab:nyc-real}
	\begin{tabular}{lrr}
		\toprule
		Method & $\mathrm{res}(x)$ & $\|x-x_{\rm ref}\|_1$ \\
		\midrule
		Product power & $3.54\times10^{-11}$ & $6.28\times10^{-12}$ \\
		Product GMRES & $3.84\times10^{-11}$ & $7.19\times10^{-12}$ \\
		Hybrid one-site ALS & $8.91\times10^{-13}$ & $1.47\times10^{-13}$ \\
		\bottomrule
	\end{tabular}
\end{table}

Table~\ref{tab:nyc-real} shows that all methods reach residuals below
$4\times10^{-11}$ and $\ell_1$ errors below $8\times10^{-12}$ with respect to the
reference solution. One-site ALS gives the smallest residual, $8.91\times10^{-13}$,
about forty times smaller than the classical solvers, and an $\ell_1$ error of
$1.47\times10^{-13}$. The TT solver thus remains accurate on observed mobility
data, with an origin--destination graph and a personalization taken directly
from the trip records.
\section{Discussion}
\label{sec:discussion}

Exact rank and numerical compressibility are distinct: spectral products
determine the former, while stochasticity and local mixing bound the latter.
The heterogeneous tests demonstrate accurate low-rank approximation without
identical factors. On the homogeneous models, however, symmetry-reduced
solvers are faster than QTT. Storage savings therefore do not imply
superior solve times.

These results assume known product coordinates and directly constructed
operators. Relabeling, edge sampling, or non-product normalization may
increase ranks. A compact PageRank vector also does not supply a sorted
ranking without additional output-dependent work. The diagnostics in
Section~\ref{sec:diagnostics} further separate approximation guarantees
from convergence of a particular solver.

Sharper approximation bounds require control of physical unfolding
singular values. For an unfolding $UHV^T$, thin QR factorizations reduce
this question to $R_UHR_V^T$, not $H$ alone. Extending Cauchy and Hankel
estimates \cite{BeckermannTownsend2017} to these weighted matrices remains
an open direction.

\section{Conclusion}
\label{sec:conclusion}

We characterize exact ranks for binary product PageRank and derive
positive, normalized approximations from local mixing. Related rank
guarantees hold for the two-block multilayer model. The experiments
confirm accurate QTT compression on structured homogeneous and
heterogeneous families, while identifying faster symmetry reductions
and limitations of the solver settings. The guarantees concern these
structured models, not arbitrary graph tensorizations.

\section*{Acknowledgment}
Anas El Hachimi would like to extend his heartfelt thanks to Marc Josien for providing him with the opportunity to discover, explore, and deepen his understanding of Quantized Tensor Train tools.

\FloatBarrier


\begin{thebibliography}{99}
	
	\bibitem{BeckermannTownsend2017}
	B.~Beckermann and A.~Townsend,
	\emph{On the singular values of matrices with displacement structure},
	SIAM Journal on Matrix Analysis and Applications, 38 (2017), pp.~1227--1248.
	
	
	\bibitem{BentbibBoubekraouiJbilou2025}
	A.~H.~Bentbib, M.~Boubekraoui, and K.~Jbilou,
	\emph{Extrapolation methods for multilinear PageRank},
	Numerical Algorithms, 98 (2025), pp.~1013--1043.
	
	\bibitem{Berkhin2005}
	P.~Berkhin,
	\emph{A survey on PageRank computing},
	Internet Mathematics, 2 (2005), pp.~73--120.
	
	\bibitem{BoltenKahlSokolovic2016}
	M.~Bolten, K.~Kahl, and S.~Sokolovi\'c,
	\emph{Multigrid methods for tensor structured Markov chains with low rank
		approximation},
	SIAM Journal on Scientific Computing, 38 (2016), pp.~A649--A667.
	
	\bibitem{BoltenEtAl2018}
	M.~Bolten, K.~Kahl, D.~Kressner, F.~Macedo, and S.~Sokolovi\'c,
	\emph{Multigrid methods combined with low-rank approximation for
		tensor-structured Markov chains},
	Electronic Transactions on Numerical Analysis, 48 (2018), pp.~348--361.
	
	\bibitem{BoubekraouiBentbibJbilou2023}
	M.~Boubekraoui, A.~H.~Bentbib, and K.~Jbilou,
	\emph{Vector Aitken extrapolation method for multilinear PageRank
		computations},
	Journal of Applied Mathematics and Computing, 69 (2023), pp.~1145--1172.
	
	\bibitem{BoubekraouiTahiri2026}
	M.~Boubekraoui and R.~Tahiri,
	\emph{An accelerated Newton--GMRES method for multilinear PageRank},
	Numerical Linear Algebra with Applications, 33 (2026), e70064.
	
	\bibitem{Buchholz1999}
	P.~Buchholz,
	\emph{Structured analysis approaches for large Markov chains},
	Applied Numerical Mathematics, 31 (1999), pp.~375--404.
	
	\bibitem{ChenNYCMobility2024}
	X.~Chen,
	\emph{Constructing human mobility tensor on NYC rideshare trip data},
	Spatiotemporal Data Computing, 7 August 2024.
	\url{https://spatiotemporal-data.github.io/NYC-mobility/rideshare/}.
	
	\bibitem{C-SSC}
	A.~Cicone and S.~Serra-Capizzano,
		\emph{Google PageRanking problem: the model and the analysis},
		Journal of Computational and Applied Mathematics, 234 (2010), no.~11, pp.~3140--3169.
	
	\bibitem{DeDomenicoEtAl2013}
	M.~De Domenico, A.~Sol\'e-Ribalta, E.~Cozzo, M.~Kivel\"a, Y.~Moreno,
	M.~A.~Porter, S.~G\'omez, and A.~Arenas,
	\emph{Mathematical formulation of multilayer networks},
	Physical Review X, 3 (2013), 041022.
	
	\bibitem{DolgovSavostyanov2014}
	S.~V.~Dolgov and D.~V.~Savostyanov,
	\emph{Alternating minimal energy methods for linear systems in higher
		dimensions},
	SIAM Journal on Scientific Computing, 36 (2014), pp.~A2248--A2271.
	
	\bibitem{FanNieZhou2018}
	J.~Fan, J.~Nie, and A.~Zhou,
	\emph{Completely positive binary tensors},
	Mathematics of Operations Research, 44 (2019), no.~3, pp.~1087--1100.
	\href{https://doi.org/10.1287/moor.2018.0963}{doi:10.1287/moor.2018.0963}.
	
	\bibitem{FernandesPlateauStewart1998}
	P.~Fernandes, B.~Plateau, and W.~J.~Stewart,
	\emph{Efficient descriptor-vector multiplications in stochastic automata
		networks},
	Journal of the ACM, 45 (1998), pp.~381--414.
	
	\bibitem{FousseEtAl2007}
	L.~Fousse, G.~Hanrot, V.~Lef\`evre, P.~P\'elissier, and
	P.~Zimmermann,
	\emph{MPFR: A multiple-precision binary floating-point library with correct
		rounding},
	ACM Transactions on Mathematical Software, 33 (2007), Article~13.
	
	\bibitem{Gautschi2004}
	W.~Gautschi,
	\emph{Orthogonal Polynomials: Computation and Approximation},
	Oxford University Press, Oxford, 2004.
	
	\bibitem{Gleich2015}
	D.~F.~Gleich,
	\emph{PageRank beyond the Web},
	SIAM Review, 57 (2015), pp.~321--363.
	
	\bibitem{GleichLimYu2015}
	D.~F.~Gleich, L.-H.~Lim, and Y.~Yu,
	\emph{Multilinear PageRank},
	SIAM Journal on Matrix Analysis and Applications, 36 (2015),
	pp.~1507--1541.
	
	\bibitem{GolubGreif2006}
	G.~H.~Golub and C.~Greif,
	\emph{An Arnoldi-type algorithm for computing PageRank},
	BIT Numerical Mathematics, 46 (2006), pp.~759--771.
	
	\bibitem{HoltzRohwedderSchneider2012}
	S.~Holtz, T.~Rohwedder, and R.~Schneider,
	\emph{The alternating linear scheme for tensor optimization in the tensor
		train format},
	SIAM Journal on Scientific Computing, 34 (2012), pp.~A683--A713.
	
	\bibitem{H-SSC}
	R.~A.~Horn and S.~Serra-Capizzano,
		\emph{A general setting for the parametric Google matrix},
		Internet Mathematics, 3 (2006), no.~4, pp.~385--411.
	
	\bibitem{IpsenSelee2008}
	I.~C.~F.~Ipsen and T.~M.~Selee,
	\emph{PageRank computation, with special attention to dangling nodes},
	SIAM Journal on Matrix Analysis and Applications, 29 (2007),
	pp.~1281--1296.
	
	\bibitem{IpsenWills}
	I.~C.~F.~Ipsen and R.~S.~Wills,
	\emph{Mathematical properties and analysis of Google's PageRank},
	author manuscript.
	\url{https://ipsen.math.ncsu.edu/ps/cedya.pdf}.
	
	\bibitem{KamvarEtAl2003}
	S.~D.~Kamvar, T.~H.~Haveliwala, C.~D.~Manning, and
	G.~H.~Golub,
	\emph{Extrapolation methods for accelerating PageRank computations},
	in Proceedings of the 12th International Conference on World Wide Web,
	2003, pp.~261--270.
	
	\bibitem{KazeevSchwab2015}
	V.~Kazeev and C.~Schwab,
	\emph{Tensor approximation of stationary distributions of chemical reaction
		networks},
	SIAM Journal on Matrix Analysis and Applications, 36 (2015),
	pp.~1221--1247.
	
	\bibitem{KemenySnell1960}
	J.~G.~Kemeny and J.~L.~Snell,
	\emph{Finite Markov Chains},
	Van Nostrand, Princeton, NJ, 1960.
	
	\bibitem{Khoromskij2011}
	B.~N.~Khoromskij,
	\emph{$O(d\log N)$-quantics approximation of $N$-$d$ tensors in
		high-dimensional numerical modeling},
	Constructive Approximation, 34 (2011), pp.~257--280.
	
	\bibitem{KivelaEtAl2014}
	M.~Kivel\"a, A.~Arenas, M.~Barthelemy, J.~P.~Gleeson, Y.~Moreno, and
	M.~A.~Porter,
	\emph{Multilayer networks},
	Journal of Complex Networks, 2 (2014), pp.~203--271.
	
	\bibitem{KoldaBader2009}
	T.~G.~Kolda and B.~W.~Bader,
	\emph{Tensor decompositions and applications},
	SIAM Review, 51 (2009), pp.~455--500.
	
	\bibitem{KolliasMohammadiGrama2012}
	G.~Kollias, S.~Mohammadi, and A.~Grama,
	\emph{Network similarity decomposition (NSD): A fast and scalable approach to
		network alignment},
	IEEE Transactions on Knowledge and Data Engineering, 24 (2012),
	pp.~2232--2243.
	
	\bibitem{KressnerMacedo2014}
	D.~Kressner and F.~Macedo,
	\emph{Low-rank tensor methods for communicating Markov processes},
	in Quantitative Evaluation of Systems (QEST 2014), Lecture Notes in Computer
	Science 8657, Springer, 2014, pp.~25--40.
	
	\bibitem{LangvilleMeyer2006}
	A.~N.~Langville and C.~D.~Meyer,
	\emph{Google's PageRank and Beyond: The Science of Search Engine Rankings},
	Princeton University Press, 2006.
	
	\bibitem{LeskovecEtAl2010}
	J.~Leskovec, D.~Chakrabarti, J.~Kleinberg, C.~Faloutsos, and
	Z.~Ghahramani,
	\emph{Kronecker graphs: an approach to modeling networks},
	Journal of Machine Learning Research, 11 (2010), pp.~985--1042.
	
	\bibitem{MeiniPoloni2018}
	B.~Meini and F.~Poloni,
	\emph{Perron-based algorithms for the multilinear PageRank},
	Numerical Linear Algebra with Applications, 25 (2018), e2177.
	
	\bibitem{Nakagawa2011}
	T.~Nakagawa,
	\emph{Stochastic Processes: With Applications to Reliability Theory},
	Springer, London, 2011.
	
	\bibitem{NassarEtAl2018}
	H.~Nassar, G.~Kollias, A.~Grama, and D.~F.~Gleich,
	\emph{Low rank methods for multiple network alignment},
	preprint, 2018.
	\href{https://arxiv.org/abs/1809.08198}{arXiv:1809.08198}.
	
	\bibitem{Oseledets2010}
	I.~V.~Oseledets,
	\emph{Approximation of $2^d\times 2^d$ matrices using tensor decomposition},
	SIAM Journal on Matrix Analysis and Applications, 31 (2010), pp.~2130--2145.
	
	\bibitem{Oseledets2011}
	I.~V.~Oseledets,
	\emph{Tensor-train decomposition},
	SIAM Journal on Scientific Computing, 33 (2011), pp.~2295--2317.
	
	\bibitem{PageEtAl1999}
	L.~Page, S.~Brin, R.~Motwani, and T.~Winograd,
	\emph{The PageRank citation ranking: bringing order to the web},
	Technical Report 1999-66, Stanford InfoLab, 1999.
	
	\bibitem{Plateau1985}
	B.~Plateau,
	\emph{On the stochastic structure of parallelism and synchronization models
		for distributed algorithms},
	ACM SIGMETRICS Performance Evaluation Review, 13 (1985), pp.~147--154.
	
	\bibitem{Seneta2006}
	E.~Seneta,
	\emph{Non-negative Matrices and Markov Chains}, 2nd ed.,
	Springer, New York, 2006.
	
	\bibitem{SerraCapizzano2005}
	S.~Serra-Capizzano,
	\emph{Jordan canonical form of the Google matrix: a potential contribution to
		the PageRank computation},
	SIAM Journal on Matrix Analysis and Applications, 27 (2005), pp.~305--312.
	
	\bibitem{ShcherbakovaTudiscoTyrtyshnikov2025}
	E.~M.~Shcherbakova, F.~Tudisco, and E.~E.~Tyrtyshnikov,
	\emph{Fast computation of eigenvector centralities for multilayer networks with
		nonnegative tensor train},
	Lobachevskii Journal of Mathematics, 46 (2025), pp.~3804--3814.
	
	\bibitem{SinghXuBerger2008}
	R.~Singh, J.~Xu, and B.~Berger,
	\emph{Global alignment of multiple protein interaction networks with
		application to functional orthology detection},
	Proceedings of the National Academy of Sciences, 105 (2008),
	pp.~12763--12768.
	
	\bibitem{Stewart1994}
	W.~J.~Stewart,
	\emph{Introduction to the Numerical Solution of Markov Chains},
	Princeton University Press, Princeton, NJ, 1994.
	
	\bibitem{TudiscoArrigoGautier2018}
	F.~Tudisco, F.~Arrigo, and A.~Gautier,
	\emph{Node and layer eigenvector centralities for multiplex networks},
	SIAM Journal on Applied Mathematics, 78 (2018), pp.~853--876.
	
	\bibitem{ZhouLange2009}
	H.~Zhou and K.~Lange,
	\emph{Composition Markov chains of multinomial type},
	Advances in Applied Probability, 41 (2009), pp.~270--291.
	
\end{thebibliography}
\end{document}